\documentclass{article}

\title{Projective Deformation Spaces of Coxeter Cubes}
\author{Yongho Seo\\
{\small Department of Mathematical Sciences, KAIST}\\
{\small\href{mailto:seojm8@kaist.ac.kr}{\texttt{seojm8@kaist.ac.kr}}}}
\date{}

\usepackage[T1]{fontenc}
\usepackage[utf8]{inputenc}
\usepackage[a4paper,margin=1.05in]{geometry}
\usepackage{graphicx}
\usepackage{subcaption}
\graphicspath{{figures/}}
\usepackage{amsmath,amssymb,amsthm,mathtools,mathrsfs}
\usepackage{enumitem}
\usepackage{hyperref}
\usepackage[strings]{underscore}
\hypersetup{
  hidelinks,
  pdftitle={Projective Deformation Spaces of Coxeter Cubes},
  pdfauthor={Yongho Seo},
  pdfkeywords={Coxeter polytopes, convex projective geometry, deformation spaces, Cartan matrices}
}

\newtheoremstyle{extrabolddef}
{\topsep}
{\topsep}
{\normalfont}
{}
{\bfseries\boldmath}
{.}
{ }
{\thmname{#1}\thmnumber{ #2}\thmnote{ (#3)}}

\newtheorem{theorem}{Theorem}[section]
\newtheorem{lemma}[theorem]{Lemma}
\newtheorem{proposition}[theorem]{Proposition}
\newtheorem{corollary}[theorem]{Corollary}

\theoremstyle{extrabolddef}
\newtheorem{definition}[theorem]{Definition}

\theoremstyle{definition}
\newtheorem{example}[theorem]{Example}
\newtheorem{question}{Question}[section]

\newcommand{\SLpm}[1]{\mathrm{SL}_{\pm}(#1,\mathbb{R})}
\DeclareMathOperator{\Hom}{Hom}
\newcommand{\Id}{\operatorname{Id}}
\newcommand{\Int}{\operatorname{Int}}
\DeclareMathOperator{\rank}{rank}
\DeclareMathOperator{\diag}{diag}
\newcommand{\Homrefc}[1]{\Hom^{\mathrm{ref}}_{#1}}
\newcommand{\Cfour}{\mathcal C}
\newcommand{\CtildeFour}{\widetilde{\mathcal C}}
\newcommand{\CO}{\mathrm{(CO)}}
\newcommand{\piG}{\pi_{\mathcal G}}
\newcommand{\SigmaG}{\Sigma(\mathcal G)}
\newcommand{\RcalG}{\mathcal R_{\mathcal G}}

\begin{document}

\maketitle

\begin{abstract}
The deformation space of a labeled combinatorial cube \(\mathcal G\) is the space of properly convex projective Coxeter cubes realizing \(\mathcal G\), up to projective equivalence preserving the marking.
We study this space when \(\mathcal G\) has a connected Coxeter diagram and fixed finite edge labels.
We prove that this space is empty if and only if \(\mathcal G\) has two opposite facet pairs such that each facet in one pair meets each facet in the other along an edge of order two.
Otherwise, it is homeomorphic to \(\mathbb R^{9-e_2}\), where \(e_2\) is the number of edges of order two.
We construct global coordinates using the two-dimensional left kernels of the Cartan matrices.
\end{abstract}

\begingroup
\par
\endgroup

\begingroup
\setlength{\baselineskip}{11pt}
\tableofcontents
\endgroup

\section{Introduction}\label{sec:intro}

A combinatorial \(3\)-polytope is a combinatorial equivalence class of convex \(3\)-polytopes.\footnote{%
	We adopt the basic definitions and conventions of Choi, Lee, and Marquis~\cite[Sections~2.1--2.2 and~2.4]{ChoiLeeMarquis2022} and Choi and Park~\cite[Sections~2.1--2.2]{ChoiPark2025}.
	Our presentation of the preliminaries follows Choi and Seo~\cite[Sections~1 and~2.1]{GeneralizationOfMarquis}.
	We reproduce some passages verbatim and adapt others to the cube setting.}
A \emph{combinatorial cube} is a combinatorial \(3\)-polytope represented by a cube.
Let \(\mathcal G\) be a combinatorial cube, and let \(S\) be its set of facets.
A \emph{marking} is a fixed indexing of the facets of \(\mathcal G\) by \(\{1,\ldots,6\}\).
We denote the indexed facets by \(\mathcal G_1,\ldots,\mathcal G_6\).
We choose the marking so that the three pairs of opposite facets have the index sets
\[
\mathcal O_1=\{1,2\},\qquad
\mathcal O_2=\{3,4\},\qquad
\mathcal O_3=\{5,6\}.
\]

Two distinct facets are called adjacent if their intersection is an edge.
We label each edge of \(\mathcal G\) by an integer at least \(2\).
A \emph{labeled combinatorial cube} is a combinatorial cube with a marking and a labeling of its edges.
We also write \(\mathcal G\) for the resulting labeled combinatorial cube.
Let \(e_2\) be the number of edges of \(\mathcal G\) labeled by \(2\).

The associated Coxeter matrix \(M=(m_{st})_{s,t\in S}\) has diagonal entries \(m_{ss}=1\).
For distinct \(s,t\in S\), the entry \(m_{st}\) is the label of their common edge when they are adjacent, and is \(\infty\) otherwise.
Under the marking, we write \(m_{ij}=m_{\mathcal G_i\mathcal G_j}\).
The associated Coxeter group is
\[
\piG
=
\left\langle S \,\middle|\,
s^2=1\ \text{for }s\in S,\quad
(st)^{m_{st}}=1\ \text{for }s\ne t\text{ with }m_{st}<\infty
\right\rangle,
\]
where we use the same symbols for facets and the corresponding generators.

The Coxeter diagram \(\SigmaG\) of \(\piG\) is the labeled graph whose node set is \(S\).
Two distinct nodes \(s,t\) are joined by an edge exactly when \(m_{st}\in\{3,4,\ldots,\infty\}\).
Each such edge has label \(m_{st}\), with the label \(3\) omitted.

The \emph{projective sphere} \(\mathbb S^3\) is the space \((\mathbb R^4\setminus\{0\})/\mathbb R_{>0}\) of positive rays.
The group of projective automorphisms of \(\mathbb S^3\) is identified with
\[
\SLpm{4}
=
\{g\in\operatorname{GL}(4,\mathbb R)\mid\det g=\pm1\}.
\]
A \emph{projective reflection} of \(\mathbb S^3\) is a projective automorphism of order two that fixes a projective hyperplane pointwise.

A \emph{Coxeter realization} of \(\mathcal G\) in \(\mathbb S^3\) is a tuple \((P,(r_s)_{s\in S})\) satisfying the following conditions.
\begin{enumerate}[label=\textup{(\roman*)},leftmargin=*,itemsep=0.15ex,topsep=0.4ex]
	\item \(P\subset\mathbb S^3\) is a properly convex projective \(3\)-polytope.
	There is a poset isomorphism from the face poset of \(\mathcal G\) to that of \(P\) sending each facet \(s\in S\) to a facet \(P_s\) of \(P\).
	\item For each facet \(s\in S\), \(r_s\in\SLpm{4}\) is a projective reflection that fixes the projective hyperplane containing \(P_s\) pointwise.
	\item If the facets \(s,t\in S\) are adjacent, then \(r_sr_t\) has order \(m_{st}\) in \(\SLpm{4}\).
	\item The subgroup \(\Gamma_P\subset\SLpm{4}\) generated by the reflections \((r_s)_{s\in S}\) satisfies
	\[
	\Int(P)\cap\gamma\Int(P)=\varnothing
	\qquad
	\text{for every }\gamma\in\Gamma_P\setminus\{1\}.
	\]
\end{enumerate}

The group \(\SLpm{4}\) acts on the Coxeter realizations of \(\mathcal G\) in \(\mathbb S^3\) by
\[
g\cdot\bigl(P,(r_s)_{s\in S}\bigr)
:=
\bigl(gP,(gr_sg^{-1})_{s\in S}\bigr).
\]
We define the deformation space of \(\mathcal G\) by
\[
\mathcal C(\mathcal G)
:=
\bigl\{
\text{Coxeter realizations }(P,(r_s)_{s\in S})
\text{ of }\mathcal G\text{ in }\mathbb S^3
\bigr\}
\big/\SLpm{4}.
\]
We specify the topology on \(\mathcal C(\mathcal G)\) in Section~\ref{subsec:reflection-vinberg}.

We allow both the polytope and the reflections in its facets to vary, while keeping the Coxeter labels and the marking fixed.
Our main result answers the following question.

\begin{question}
	\label{ques:deformation-space}
	Let \(\mathcal G\) be a labeled combinatorial cube with connected Coxeter diagram.
	\begin{enumerate}[label=\textup{(\arabic*)},leftmargin=*]
		\item When is \(\mathcal C(\mathcal G)\) nonempty?
		\item What is its global topology when it is nonempty?
	\end{enumerate}
\end{question}

Hyperbolic realizations provide a natural starting point for the projective deformation problem.
Andreev~\cite{Andreev1970,AndreevFinite1970} characterized finite-volume non-obtuse hyperbolic \(3\)-polyhedra other than tetrahedra by their combinatorial types and dihedral angles, with uniqueness up to isometry.
Roeder, Hubbard, and Dunbar~\cite[Theorem~1.4]{RoederHubbardDunbar2007} give a new proof of the compact case.
In the Klein model, a compact hyperbolic realization of \(\mathcal G\) and the reflections in its facets define a point of \(\mathcal C(\mathcal G)\), called the hyperbolic point.
Andreev's theorem does not describe the projective deformations of this realization.

A \emph{restricted deformation space} is obtained by fixing the polytope up to projective equivalence and allowing only the reflections in its facets to vary.
Choi~\cite[Theorem~1]{Choi2006} proved that each nonempty restricted deformation space of an orderable Coxeter \(3\)-orbifold of normal type is a smooth manifold (with normal type understood in the revised sense of Choi and Park~\cite[Definition~4.4 and Theorem~4.7]{ChoiPark2025}).
Choi, Hodgson, and Lee~\cite[Theorem~2 and Section~4.4]{CHL} computed the local dimensions of the restricted deformation spaces at the hyperbolic points for all \(34\) compact hyperbolic Coxeter cubes with edge labels in \(\{2,3\}\), counted up to symmetries of the cube.
These results concern the restricted spaces, not the full deformation spaces considered here.

Choi and Park~\cite[Theorem~1.2]{ChoiPark2025} proved that the full deformation space of an orderable labeled combinatorial \(3\)-polytope of normal type is a smooth manifold provided that its underlying polytope is not a cone over a polygon.
In any ordering of the facets of a cube, the last facet shares all four of its edges with earlier facets.
Since the orderability condition~\cite[Definition~4.1]{ChoiPark2025} allows at most three such edges, no cube is orderable.
This smoothness theorem therefore does not apply to cubes.

Choi and Lee~\cite[Section~5.1]{ChoiLee2015} observed that every compact hyperbolic Coxeter cube is weakly orderable.
Suppose that \(\mathcal G\) admits a compact hyperbolic realization.
By their Corollaries~1.1 and~3.1, the hyperbolic point has a neighborhood in \(\mathcal C(\mathcal G)\) homeomorphic to an open cell of dimension \(9-e_2\).
In particular, this local description of the full deformation space applies to all \(34\) cubes studied by Choi, Hodgson, and Lee~\cite[Theorem~2 and Section~4.4]{CHL}.

Global descriptions are available for truncation polytopes, whose combinatorial types are obtained from simplices by a finite sequence of vertex truncations.
Marquis~\cite[Corollary~3.18]{Marquis2010} proved that the deformation space of a labeled truncation \(3\)-polytope, if nonempty, is a finite disjoint union of open cells of the same dimension.
Choi, Lee, and Marquis~\cite[Theorem~A]{ChoiLeeMarquis2022} proved the same conclusion for irreducible, large, \(2\)-perfect labeled truncation polytopes in dimensions at least four.
The global topology of the full deformation spaces of Coxeter cubes has not previously been determined in general.

To establish nonemptiness, we use generalized hyperbolic realizations with finite, ideal, or hyperideal vertices.
Building on the hyperideal realization theory of Bao and Bonahon~\cite{BaoBonahon2002}, Atkinson~\cite[Theorem~4]{Atkinson2011} gave an angle criterion for generalized non-obtuse hyperbolic polyhedra.
For a cube, this criterion reduces to the condition that the sum of the dihedral angles along each of its three prismatic \(4\)-circuits is less than \(2\pi\).
Each circuit is determined by two pairs of opposite facets.
For the angles \(\pi/m_{ij}\), these inequalities hold exactly when no such circuit has all four edge labels equal to \(2\).
When these inequalities hold, reflections in the supporting hyperplanes of a generalized hyperbolic realization determine a point of \(\mathcal C(\mathcal G)\), as shown in Section~\ref{sec:nonemptiness}.

We say that \(\mathcal G\) satisfies \(\CO\) if some prismatic \(4\)-circuit has all four edge labels equal to \(2\).
Equivalently, there exist distinct \(p,q\in\{1,2,3\}\) such that
\[
m_{ij}=2
\qquad
\text{for every }i\in\mathcal O_p\text{ and }j\in\mathcal O_q.
\]
For these \(p\) and \(q\), every standard generator of \(\piG\) indexed by \(\mathcal O_p\) commutes with every standard generator indexed by \(\mathcal O_q\).
With this notation, our main result is as follows.

\begin{theorem}\label{thm:main}
	Let \(\mathcal G\) be a labeled combinatorial cube.
	Assume that its Coxeter diagram is connected.
	Let \(e_2\) be the number of edges of \(\mathcal G\) labeled by \(2\).
	Then the following statements hold:
	\begin{enumerate}[label=\textup{(\roman*)},itemsep=0.2ex,topsep=0.4ex]
		\item If \(\mathcal G\) satisfies \(\CO\), then \(\mathcal C(\mathcal G)=\varnothing\).
		\item If \(\mathcal G\) does not satisfy \(\CO\), then \(\mathcal C(\mathcal G)\) is homeomorphic to \(\mathbb R^{9-e_2}\).
	\end{enumerate}
\end{theorem}

When \(\mathcal G\) admits a compact hyperbolic realization, Theorem~\ref{thm:main} extends the local result of Choi and Lee~\cite[Corollary~1.1 and Section~5.1]{ChoiLee2015} from a neighborhood of the hyperbolic point to the entire deformation space \(\mathcal C(\mathcal G)\).
The theorem also applies to labelings that admit no compact hyperbolic realization.
Under the connectedness hypothesis, the three prismatic \(4\)-circuit inequalities are necessary and sufficient for \(\mathcal C(\mathcal G)\) to be nonempty.

We outline the proof of Theorem~\ref{thm:main} in three steps.
First, we establish the nonemptiness criterion.
For any Coxeter realization, an associated Cartan matrix factors through \(\mathbb R^4\) and thus has rank at most \(4\).
If \(\CO\) holds, we show that the same matrix must have rank at least \(5\).
Hence \(\mathcal C(\mathcal G)=\varnothing\).
Conversely, when \(\CO\) fails, Atkinson's theorem supplies a generalized hyperbolic realization whose facet reflections yield a point of \(\mathcal C(\mathcal G)\).

Next, we identify the nonempty deformation space with a set of normalized Cartan matrices of rank \(4\).
We then prove that the map assigning the Cartan matrix is transverse to the stratum of \(6\times6\) matrices of rank \(4\).
The preimage of this stratum is therefore a smooth submanifold of codimension \(4\) in the parameter space.
Since the parameter space has dimension \(13-e_2\), the preimage has dimension \(9-e_2\).

Finally, we construct global coordinates in Section~\ref{sec:global-cells}.
We define normalized positive weights using the left kernels of the Cartan matrices.
These weights determine each matrix up to positive diagonal conjugation.
We show that the parameter domain is a product of an open cell and a Euclidean space.
The allowed facet sums form an open cell, and the additional parameters vary freely over \(\mathbb R\).
This proves that \(\mathcal C(\mathcal G)\) is homeomorphic to \(\mathbb R^{9-e_2}\).

The remainder of the paper is organized as follows.
In Section~\ref{sec:preliminaries}, we fix conventions, introduce reflection pairs and the Vinberg conditions, and define the topology on \(\mathcal C(\mathcal G)\).
Section~\ref{sec:chamber-strictness} shows that the marked chamber is a cube, proves strictness, and establishes the rank obstruction under \(\CO\), while Section~\ref{sec:nonemptiness} applies Atkinson's theorem to prove nonemptiness when \(\CO\) fails.
In Section~\ref{sec:cartan-quotients}, we identify the deformation space with the set of normalized compatible Cartan matrices of rank \(4\).
Section~\ref{sec:transversality} then proves transversality and deduces smoothness and the dimension formula.
Section~\ref{sec:global-cells} constructs global coordinates and proves the open cell statement.
Finally, Section~\ref{sec:examples} presents two examples.

{\textbf{Acknowledgements.}
This work was carried out during the author's doctoral studies at KAIST.
The author thanks his advisor, Suhyoung Choi, for his guidance and encouragement, and Juseop Lee for helpful discussions.

This research was supported by the Basic Science Research Program through the National Research Foundation of Korea (NRF) funded by the Ministry of Science and ICT (No.~RS-2022-NR070529).
}

{\textbf{Use of AI tools.}
	The author used OpenAI Codex for language editing.
	A preliminary draft of this paper used the two-dimensional left kernels of the Cartan matrices to construct global coordinates in some cases.
	The author asked ChatGPT to develop a uniform proof of Theorem~\ref{thm:main}\textup{(ii)} using these kernels.
	ChatGPT proposed mathematical constructions and arguments for the uniform proof in Section~\ref{sec:global-cells}, including the normalized edge weights and the initial statements and proofs of Lemmas~\ref{lem:global-kernel-reconstruction} and~\ref{lem:global-block-reconstruction}.
	The author takes full responsibility for the content of this paper.
}

\section{Coxeter systems and reflection pairs}\label{sec:preliminaries}

Section~\ref{subsec:projective-coxeter-conventions} fixes the projective and Coxeter conventions for a labeled combinatorial cube \(\mathcal G\).
Section~\ref{subsec:reflection-vinberg} introduces reflection pairs and the Vinberg conditions and defines the topology on \(\Cfour(\mathcal G)\).
In this section, we also define strictness and semialgebraic sets.

\subsection{Projective polytopes and the Coxeter system associated with \texorpdfstring{\(\mathcal G\)}{G}}\label{subsec:projective-coxeter-conventions}

We follow the conventions of Choi and Seo~\cite[Section~2.1]{GeneralizationOfMarquis} for projective polytopes and Coxeter systems.
Set \(V=\mathbb R^4\).
The \emph{projective sphere} is the space
\[
\mathbb S^3=\mathbb S(V)=(V\setminus\{0\})/\mathbb R_{>0}
\]
of positive rays in \(V\).
For a subset \(\mathscr A\subset V\), let \(\mathbb S(\mathscr A)\) denote the image of \(\mathscr A\setminus\{0\}\) in \(\mathbb S(V)\).
The group of projective automorphisms of \(\mathbb S(V)\) is identified with
\[
\SLpm{4}
=
\{g\in\operatorname{GL}(V)\mid \det g=\pm1\}.
\]
Indeed, every class in \(\operatorname{GL}(V)/\mathbb R_{>0}\) has a unique representative of determinant \(\pm1\).
A \emph{projective hyperplane} in \(\mathbb S(V)\) is a subset \(\mathbb S(W)\), where \(W\subset V\) is a linear hyperplane.

A \emph{projective reflection} of \(\mathbb S(V)\) is a projective automorphism of order two that fixes a projective hyperplane pointwise.
Every projective reflection \(r\in\SLpm{4}\) has the form
\[
r=\Id-\alpha\otimes v,
\qquad
\alpha\in V^*,
\quad
v\in V,
\quad
\alpha(v)=2.
\]
Here \((\alpha\otimes v)(x)=\alpha(x)v\) for \(x\in V\).
The projective hyperplane \(\mathbb S(\operatorname{ker}\alpha)\) is called the \emph{support} of \(r\).
The ordered pair \((\alpha,v)\) is determined by \(r\) up to the rescaling
\[
(\alpha,v)
\longmapsto
(\lambda\alpha,\lambda^{-1}v),
\qquad
\lambda\in\mathbb R^*.
\]

An \emph{affine chart} of \(\mathbb S(V)\) is a connected component of \(\mathbb S(V)\setminus\mathbb S(W)\), where \(W\) is a linear hyperplane of \(V\).
A subset \(\Omega\subset \mathbb S(V)\) is \emph{convex} if there exists a convex cone \(U\subset V\) such that \(\Omega=\mathbb S(U)\).
It is \emph{properly convex} if it is convex and its closure in \(\mathbb S(V)\) is contained in an affine chart.
Equivalently, \(\Omega\) is convex and bounded in some affine chart.

For a nonzero linear form \(\alpha\in V^*\), the associated closed \emph{projective half-space} is
\[
H^-_\alpha
=
\mathbb S\bigl(\{x\in V\mid \alpha(x)\le0\}\bigr).
\]
A finite half-space presentation is \emph{irredundant} if deleting any half-space changes the intersection.
A \emph{projective polytope} in \(\mathbb S(V)\) is a properly convex subset \(P\subset \mathbb S(V)\) with nonempty interior that admits an irredundant finite half-space presentation
\[
P
=
\bigcap_{i=1}^N H^-_{\alpha_i},
\]
for some nonzero linear forms \(\alpha_1,\ldots,\alpha_N\in V^*\).
In an affine chart containing \(P\), the faces of \(P\) are the usual faces of the corresponding compact affine polytope.
We write \(\mathcal F(P)\) for the face lattice of \(P\), ordered by inclusion.
The empty face has rank \(-1\), and each nonempty face has rank equal to its dimension.
A \emph{facet} of a \(d\)-polytope is a face of codimension \(1\).
An \emph{edge} is a \(1\)-dimensional face, and a \emph{vertex} is a \(0\)-dimensional face.

Two convex \(3\)-polytopes are combinatorially equivalent if their face lattices are isomorphic.
A \emph{combinatorial \(3\)-polytope} is a combinatorial equivalence class of convex \(3\)-polytopes.
For such a combinatorial polytope \(\mathcal G\), we choose a representative face poset and denote it by \(\mathcal F(\mathcal G)\).
A \emph{combinatorial cube} is a combinatorial \(3\)-polytope represented by a cube.

\begin{definition}\label{def:labeled-cube}
	Let \(\mathcal G\) be a combinatorial cube, and let \(S\) and \(E(\mathcal G)\) be its sets of facets and edges, respectively.
	A \emph{marking} is a fixed indexing of the facets of \(\mathcal G\) by \(\{1,\ldots,6\}\), specified by a bijection
	\[
	\{1,\ldots,6\}\longrightarrow S,
	\qquad
	i\longmapsto\mathcal G_i.
	\]
	A \emph{labeling} on \(\mathcal G\) is a function
	\[
	m:E(\mathcal G)\longrightarrow\{2,3,\ldots\}.
	\]
	A \emph{labeled combinatorial cube} is a combinatorial cube with a marking and a labeling of its edges.
	An isomorphism between two such objects is an isomorphism of ranked face posets preserving the facet indices and the Coxeter labels.
\end{definition}

We also write \(\mathcal G\) for the resulting labeled combinatorial cube.
In indexed families and matrices, we use the marking to abbreviate the subscript \(\mathcal G_i\) by \(i\).
We choose the marking so that the three pairs of opposite facets have the index sets
\[
\mathcal O_1=\{1,2\},
\qquad
\mathcal O_2=\{3,4\},
\qquad
\mathcal O_3=\{5,6\}.
\]

For faces \(F,F'\in\mathcal F(\mathcal G)\), we write \(F\cap F'\) for their meet.
Two distinct facets are called adjacent if their intersection is an edge.
For adjacent facets \(s,t\in S\), the notation \(s\cap t\) therefore denotes their common edge.
The labeling determines the Coxeter matrix \(M=(m_{st})_{s,t\in S}\) as follows:
\[
m_{st}
=
\begin{cases}
	1,
	&s=t,\\
	m(s\cap t),
	&s\ne t\text{ and }s,t\text{ are adjacent},\\
	\infty,
	&s\ne t\text{ and }s,t\text{ are not adjacent}.
\end{cases}
\]
Under the marking, we write \(m_{ij}=m_{\mathcal G_i\mathcal G_j}\).
If the facets \(\mathcal G_i\) and \(\mathcal G_j\) are adjacent, then \(m_{ij}=m(\mathcal G_i\cap\mathcal G_j)\).
Thus \(m_{12}=m_{34}=m_{56}=\infty\).

The Coxeter group associated with \(M\) is
\[
\piG
=
\left\langle S \,\middle|\,
s^2=1\ \text{for }s\in S,\quad
(st)^{m_{st}}=1\ \text{for }s\ne t\text{ with }m_{st}<\infty
\right\rangle.
\]
We use the same symbols for facets and the corresponding generators.

The Coxeter diagram \(\SigmaG\) of \(\piG\) is the labeled graph whose node set is \(S\).
Two distinct nodes \(s,t\) are joined by an edge exactly when \(m_{st}\in\{3,4,\ldots,\infty\}\).
Each such edge has label \(m_{st}\), with the label \(3\) omitted.
In particular, the nodes with indices in each \(\mathcal O_p\) are joined by an edge labeled by \(\infty\).
We call \(\piG\) \emph{irreducible} if \(\SigmaG\) is connected.

Let \(e_2\) be the number of edges of \(\mathcal G\) labeled by \(2\).
Let \(e_+=12-e_2\) denote the number of edges of \(\mathcal G\) whose labels are greater than \(2\).

\begin{definition}\label{def:CO}
	The labeled combinatorial cube \(\mathcal G\) satisfies condition \(\CO\) if there exist distinct indices \(p,q\in\{1,2,3\}\) such that
	\[
	m_{ij}=2
	\qquad
	\text{for every }i\in\mathcal O_p\text{ and }j\in\mathcal O_q.
	\]
	Equivalently, there exist distinct \(p,q\in\{1,2,3\}\) such that every standard generator of \(\piG\) indexed by \(\mathcal O_p\) commutes with every standard generator indexed by \(\mathcal O_q\).
\end{definition}

\subsection{Reflection pairs, Vinberg conditions, and the deformation space}\label{subsec:reflection-vinberg}

A \emph{reflection pair} on \(V\) indexed by \(S\) is a family
\[
\mathbf a=(\alpha_s,v_s)_{s\in S}
\in(V^*\times V)^S
\]
such that \(\alpha_s(v_s)=2\) for every \(s\in S\).
The \(s\)-component of \(\mathbf a\) defines the projective reflection
\[
r_s=\Id-\alpha_s\otimes v_s.
\]

A representation \(\rho:\piG\to\SLpm{4}\) is \emph{reflection-generated} if \(\rho(s)\) is a projective reflection for every \(s\in S\).
A \emph{reflection pair for \(\rho\)} is a reflection pair \(\mathbf a\) on \(V\) such that \(\rho(s)=r_s\) for every \(s\in S\).

The \emph{Cartan matrix} associated with \(\mathbf a\) is \(C_{\mathbf a}=(c_{st})_{s,t\in S}\), with entries \(c_{st}=\alpha_s(v_t)\).
The \emph{Cartan products} are \(\mu_{st}=c_{st}c_{ts}\) for \(s,t\in S\).
The associated \emph{fundamental cone} is
\[
\widetilde\Delta_{\mathbf a}
=
\{x\in V\mid \alpha_s(x)\le0\text{ for every }s\in S\}.
\]
The \emph{fundamental chamber} is its projectivization \(P_{\mathbf a}=\mathbb S(\widetilde\Delta_{\mathbf a})\subset\mathbb S^3\).

\begin{definition}\label{def:vinberg-conditions}
	A reflection pair \(\mathbf a\) on \(V\) is \emph{\(\mathcal G\)-compatible} if it satisfies the following \emph{Vinberg conditions}:
	\begin{enumerate}[label=\textup{(V\arabic*)},labelindent=\parindent,leftmargin=*,itemsep=0.2ex,topsep=0.4ex]
		\item \(c_{st}=0\) for all \(s\ne t\) with \(m_{st}=2\).
		\item \(c_{st}<0\) for all \(s\ne t\) with \(m_{st}\ne2\).
		\item \(c_{st}c_{ts}=4\cos^2(\pi/m_{st})\) for all \(s\ne t\) with \(2<m_{st}<\infty\).
		\item \(c_{st}c_{ts}\ge4\) for all \(s\ne t\) with \(m_{st}=\infty\).
		\item \(\widetilde\Delta_{\mathbf a}\) has nonempty interior in \(V\).
	\end{enumerate}

	A real matrix \(C=(c_{st})_{s,t\in S}\) with diagonal entries equal to \(2\) is \emph{weakly compatible with \(M\)} if it satisfies conditions \textup{(V1)}--\textup{(V3)}.
	It is \emph{compatible with \(M\)} if it also satisfies condition \textup{(V4)}.
	A reflection-generated representation is called a \emph{\(\mathcal G\)-compatible representation} if it admits a \(\mathcal G\)-compatible reflection pair.
	We denote by \(\Homrefc{\mathcal G}\bigl(\piG,\SLpm{4}\bigr)\) the set of \(\mathcal G\)-compatible representations into \(\SLpm{4}\).
\end{definition}

Conditions \textup{(V1)}--\textup{(V3)} imply that the assignment \(s\mapsto r_s\) extends to a homomorphism \(\rho_{\mathbf a}:\piG\to\SLpm{4}\).
For a \(\mathcal G\)-compatible reflection pair \(\mathbf a\), Vinberg~\cite[Theorems~1--2 and Propositions~6 and~13]{Vinberg1971} shows that \(\rho_{\mathbf a}\) is faithful and has discrete image.
The union of the \(\rho_{\mathbf a}(\piG)\)-translates of \(\widetilde\Delta_{\mathbf a}\) is convex, and translates by distinct group elements have disjoint interiors.
The group \(\rho_{\mathbf a}(\piG)\) acts properly discontinuously on the interior of this union.

Let \((\lambda_s)_{s\in S}\in(\mathbb R^*)^S\), and set \(D=\diag(\lambda_s)_{s\in S}\).
The rescaling \((\alpha_s,v_s)\mapsto(\lambda_s\alpha_s,\lambda_s^{-1}v_s)\) leaves every \(r_s\) unchanged and sends \(C_{\mathbf a}\) to \(DC_{\mathbf a}D^{-1}\).
The rescaling preserves each supporting half-space \(H^-_{\alpha_s}\) if and only if \(\lambda_s>0\) for every \(s\in S\).
Following Danciger et al.~\cite[Definition~3.3]{DGKLM}, we say that two Cartan matrices weakly compatible with \(M\) are \emph{diagonally equivalent} if they differ by conjugation by a positive diagonal matrix.
The Cartan products \(\mu_{st}\) are constant on each diagonal equivalence class.

Let \(\rho\in\Homrefc{\mathcal G}\bigl(\piG,\SLpm{4}\bigr)\).
We call \(\rho\) \emph{strict} if one, and hence every, Cartan matrix \(C=(c_{st})_{s,t\in S}\) of \(\rho\) satisfies
\[
c_{st}c_{ts}>4
\qquad
\text{for every pair }\{s,t\}\text{ with }m_{st}=\infty.
\]
The pairs with \(m_{st}=\infty\) are exactly the three opposite-facet pairs \(\{1,2\}\), \(\{3,4\}\), and \(\{5,6\}\).
Thus strictness is equivalent to \(\mu_{12}>4\), \(\mu_{34}>4\), and \(\mu_{56}>4\).

The group \(\mathcal H=\SLpm{4}\times(\mathbb R_{>0})^S\) acts on the set of \(\mathcal G\)-compatible reflection pairs by
\[
\bigl(g,(\lambda_s)_{s\in S}\bigr)\cdot(\alpha_s,v_s)_{s\in S}
=
\bigl(\lambda_s\alpha_s\circ g^{-1},\lambda_s^{-1}gv_s\bigr)_{s\in S}.
\]

Let \(\CtildeFour(\mathcal G)\) be the set of \(\mathcal G\)-compatible reflection pairs \(\mathbf a\) satisfying the following conditions:
\begin{enumerate}[label=\textup{(\roman*)},leftmargin=*]
	\item \(P_{\mathbf a}\) is a projective \(3\)-polytope.
	\item There is a poset isomorphism \(\mathcal F(\mathcal G)\to\mathcal F(P_{\mathbf a})\) sending each facet \(\mathcal G_i\) to \(P_{\mathbf a}\cap\mathbb S(\operatorname{ker}\alpha_i)\).
\end{enumerate}

We equip \(\CtildeFour(\mathcal G)\) with the subspace topology inherited from \((V^*\times V)^S\).
The action of \(\mathcal H\) preserves \(\CtildeFour(\mathcal G)\).
By Vinberg~\cite[Proposition~17]{Vinberg1971}, every Coxeter realization of \(\mathcal G\) admits a \(\mathcal G\)-compatible reflection pair.
Thus the assignment \(\mathbf a\mapsto\bigl[(P_{\mathbf a},(r_s)_{s\in S})\bigr]\) defines a surjection from \(\CtildeFour(\mathcal G)\) onto \(\Cfour(\mathcal G)\).

For a fixed Coxeter realization, the marked supporting half-spaces and reflections determine the reflection pair uniquely up to positive rescaling.
Thus the fibers of this map are exactly the \(\mathcal H\)-orbits.
We give \(\Cfour(\mathcal G)\) the quotient topology induced by this map.
The induced bijection \(\CtildeFour(\mathcal G)/\mathcal H\to\Cfour(\mathcal G)\) is then a homeomorphism, and we henceforth identify these spaces.

A subset of \(\mathbb R^N\) is \emph{semialgebraic} if it is a finite union of sets defined by finitely many polynomial equations and strict inequalities with real coefficients~\cite[Definition~2.1.4]{BCR}.
For a nonempty semialgebraic set \(Y\), we write \(\operatorname{dim} Y\) for its semialgebraic dimension~\cite[Definition~2.8.1]{BCR}.

\section{Cube chambers, strictness, and the rank obstruction}\label{sec:chamber-strictness}

In this section, we first show that the fundamental chamber of every \(\mathcal G\)-compatible reflection pair is a projective \(3\)-polytope with the marked face poset of \(\mathcal G\).
When \(\SigmaG\) is connected, we deduce that every \(\mathcal G\)-compatible representation is strict.
We also show that \(\CO\) forces every Cartan matrix of a strict \(\mathcal G\)-compatible representation to have rank at least \(5\).

\begin{lemma}\label{lem:cube-chamber}
	Let \(\mathcal G\) be a labeled combinatorial cube.
	Let \(\mathbf a=(\alpha_s,v_s)_{s\in S}\) be a \(\mathcal G\)-compatible reflection pair on \(V\), and set \(P=P_{\mathbf a}\).
	Then
	\[
	\bigcap_{s\in S}\ker\alpha_s=\{0\}.
	\]
	Moreover, \(P\) is a projective \(3\)-polytope.
	There is a poset isomorphism \(\mathcal F(\mathcal G)\to\mathcal F(P)\) sending each facet \(\mathcal G_i\) to \(P\cap\mathbb S(\operatorname{ker}\alpha_i)\).
	In particular, \(\mathbf a\in\CtildeFour(\mathcal G)\).
\end{lemma}

\begin{proof}
	Choose \(x_0\in\Int(\widetilde\Delta_{\mathbf a})\).
	Then \(\alpha_s(x_0)<0\) for every \(s\in S\).
	Set
	\[
	q_s=\frac{\alpha_s}{-\alpha_s(x_0)}
	\quad(s\in S),
	\qquad
	Q=\operatorname{conv}\{q_s:s\in S\}\subset V^*.
	\]
	Since \(Q\) lies in the affine hyperplane \(\{\beta\in V^*:\beta(x_0)=-1\}\), we have \(\dim Q\le3\).

	For each \(s\in S\), set \(x_s=x_0-\frac{1}{2}\alpha_s(x_0)v_s\).
	Then \(\alpha_s(x_s)=0\).
	For \(u\ne s\), conditions \textup{(V1)}--\textup{(V2)} give
	\[
	\alpha_u(x_s)
	=
	\alpha_u(x_0)-\frac{\alpha_s(x_0)}{2}c_{us}
	<0.
	\]
	The linear functional \(\beta\mapsto\beta(x_s)\) therefore attains its maximum value \(0\) on \(Q\) uniquely at \(q_s\).
	Thus the points \(q_s\) are distinct, and \(Q\) has exactly these six vertices.

	Let \(s,t\in S\) be adjacent facets of \(\mathcal G\).
	Since \(\mu_{st}<4\) and \(c_{st},c_{ts}\le0\), the matrix
	\[
	B=
	\begin{pmatrix}
		2&c_{st}\\
		c_{ts}&2
	\end{pmatrix}
	\]
	is invertible, and its inverse has nonnegative entries and positive diagonal entries.
	Define \(\zeta_s\) and \(\zeta_t\) by
	\[
	\begin{pmatrix}
		\zeta_s\\
		\zeta_t
	\end{pmatrix}
	=
	-B^{-1}
	\begin{pmatrix}
		\alpha_s(x_0)\\
		\alpha_t(x_0)
	\end{pmatrix}.
	\]
	Both \(\zeta_s\) and \(\zeta_t\) are positive.
	Set \(x_{st}=x_0+\zeta_sv_s+\zeta_tv_t\).
	Then \(\alpha_s(x_{st})=\alpha_t(x_{st})=0\).
	For \(u\notin\{s,t\}\), conditions \textup{(V1)}--\textup{(V2)} give
	\[
	\alpha_u(x_{st})
	=
	\alpha_u(x_0)+\zeta_sc_{us}+\zeta_tc_{ut}
	<0.
	\]
	On \(Q\), the functional \(\beta\mapsto\beta(x_{st})\) is nonpositive and vanishes precisely on \([q_s,q_t]\).
	Hence \([q_s,q_t]\) is an edge of \(Q\).

	The twelve edges of \(\mathcal G\) thus determine twelve distinct edges of \(Q\).
	A polytope of dimension at most two with six vertices has at most six edges.
	Hence \(\dim Q=3\).
	The graph of \(Q\) is a simple planar graph on six vertices and therefore has at most twelve edges.
	It consequently coincides with the octahedral graph prescribed by the facet adjacencies of \(\mathcal G\).
	By Ziegler~\cite[Remark~3.13(2)]{Ziegler1995}, the correspondence \(\mathcal G_i\mapsto q_i\) extends to an inclusion-reversing bijection \(\mathcal F(\mathcal G)\to\mathcal F(Q)\).

	The affine hull of \(Q\) is the hyperplane \(\{\beta\in V^*:\beta(x_0)=-1\}\).
	Since this hyperplane does not contain the origin, the covectors \(q_s\) span \(V^*\).
	Consequently,
	\[
	\bigcap_{s\in S}\ker\alpha_s
	=
	\bigcap_{s\in S}\ker q_s
	=
	\{0\}.
	\]
	Thus \(\widetilde\Delta_{\mathbf a}\) is pointed.
	Since it is a closed polyhedral cone with nonempty interior, its projectivization \(P\) is a properly convex projective \(3\)-polytope.

	Since each \(q_s\) is a positive multiple of \(\alpha_s\), we have
	\[
	\widetilde\Delta_{\mathbf a}
	=
	\{x\in V:\beta(x)\le0\text{ for every }\beta\in Q\}.
	\]
	Cone polarity gives an inclusion-reversing bijection \(\mathcal F(Q)\to\mathcal F(P)\) sending each vertex \(q_i\) to the facet \(P\cap\mathbb S(\operatorname{ker}\alpha_i)\).
	The composition \(\mathcal F(\mathcal G)\to\mathcal F(Q)\to\mathcal F(P)\) is therefore a poset isomorphism preserving the facet indices.
	Hence \(\mathbf a\in\CtildeFour(\mathcal G)\).
\end{proof}

By Lemma~\ref{lem:cube-chamber}, every \(\mathcal G\)-compatible representation is induced by a Coxeter realization of \(\mathcal G\).
Since every cube is simple, we obtain the following proposition from Choi and Seo~\cite[Lemma~5.3]{GeneralizationOfMarquis}.

\begin{proposition}\label{prop:strictness}
	Let \(\mathcal G\) be a labeled combinatorial cube.
	Assume that \(\SigmaG\) is connected.
	Then every \(\mathcal G\)-compatible representation \(\rho:\piG\longrightarrow\SLpm{4}\) is strict.
\end{proposition}

\begin{lemma}\label{lem:CO-rank}
	Let \(\mathcal G\) be a labeled combinatorial cube.
	Let \(\rho\in\Homrefc{\mathcal G}\bigl(\piG,\SLpm{4}\bigr)\) be strict, and let \(C=(c_{ij})\) be the Cartan matrix of a \(\mathcal G\)-compatible reflection pair for \(\rho\).
	If \(\mathcal G\) satisfies \(\CO\), then \(\rank C\ge5\).
\end{lemma}

\begin{proof}
	After permuting the three pairs of opposite facets, we may assume that \(\CO\) holds for \(\mathcal O_1=\{1,2\}\) and \(\mathcal O_2=\{3,4\}\).
	Then \(c_{ij}=c_{ji}=0\) for \(i\in\mathcal O_1,\ j\in\mathcal O_2\).
	The principal \(4\times4\) submatrix indexed by \(\{1,2,3,4\}\) is
	\[
	A=
	\begin{pmatrix}2&c_{12}\\c_{21}&2\end{pmatrix}
	\oplus
	\begin{pmatrix}2&c_{34}\\c_{43}&2\end{pmatrix}.
	\]
	Since \(\rho\) is strict, we have \(c_{12}c_{21}>4\) and \(c_{34}c_{43}>4\).
	Both blocks have negative determinants, and hence \(\det A>0\).
	Every entry of each block inverse is negative.

	Consider the principal submatrix \(B\) indexed by \(\{1,2,3,4,5\}\), which has the form
	\[
	B=
	\begin{pmatrix}
		A&x\\
		y^{\mathsf T}&2
	\end{pmatrix},
	\qquad
	x=(c_{15},c_{25},c_{35},c_{45})^{\mathsf T},
	\qquad
	y=(c_{51},c_{52},c_{53},c_{54})^{\mathsf T}.
	\]
	Since \(C\) is compatible with \(M\), all entries of \(x\) and \(y\) are nonpositive.
	The matrix \(A^{-1}\) is block diagonal, and each diagonal block has negative entries.
	Thus \(A^{-1}x\ge0\).
	It follows that \(y^{\mathsf T}A^{-1}x\le0\).
	By the Schur-complement formula, we obtain
	\[
	\det B
	=
	\det A\bigl(2-y^{\mathsf T}A^{-1}x\bigr)
	\ge2\det A
	>0.
	\]
	Thus \(B\) is nonsingular.
	Since \(B\) is a \(5\times5\) principal submatrix of \(C\), we have \(\rank C\ge5\).
\end{proof}

\section{Nonemptiness criterion}\label{sec:nonemptiness}

In this section, we apply Atkinson's generalized Andreev theorem to obtain a generalized hyperbolic realization of \(\mathcal G\) when \(\mathcal G\) fails \(\CO\).
When \(\SigmaG\) is connected, we combine this existence result with the strictness and rank obstruction in Section~\ref{sec:chamber-strictness} to obtain the exact nonemptiness criterion for \(\Cfour(\mathcal G)\).

We use Atkinson's terminology~\cite[Section~2]{Atkinson2011} for generalized hyperbolic polyhedra in the Klein model.
The vertices, defined using the extended supporting planes, may lie in \(\mathbb H^3\), on \(\partial\mathbb H^3\), or outside \(\overline{\mathbb H^3}\).
They are called \emph{finite}, \emph{ideal}, and \emph{hyperideal}, respectively.

For \(k\ge3\), a cyclic sequence of \(k\) distinct facets of \(\mathcal G\) is called a \emph{prismatic \(k\)-circuit} if consecutive facets meet along edges whose endpoint sets are pairwise disjoint~\cite[Definition~2.19]{Marquis2010}.
The sequence is considered up to cyclic permutation and reversal.

A cube has no prismatic \(3\)-circuit.
No two facets of a cube meet only at a vertex.
Its three prismatic \(4\)-circuits are obtained by choosing two of the three opposite facet pairs and alternating between the chosen pairs.

\begin{theorem}[{Atkinson~\cite[Theorem~4]{Atkinson2011}}]\label{thm:andreev}
	Let \(\mathcal G\) be a marked combinatorial cube with facets \(\mathcal G_1,\ldots,\mathcal G_6\), where \(\mathcal O_1=\{1,2\}\), \(\mathcal O_2=\{3,4\}\), and \(\mathcal O_3=\{5,6\}\) index the three pairs of opposite facets.
	Let \(\Theta:E(\mathcal G)\to(0,\pi/2]\) be a non-obtuse angle labeling.
	Then \((\mathcal G,\Theta)\) is realizable as a generalized hyperbolic polyhedron if and only if, for every \(1\le p<q\le3\),
	\[
	\sum_{i\in\mathcal O_p}
	\sum_{j\in\mathcal O_q}
	\Theta(\mathcal G_i\cap\mathcal G_j)
	<2\pi.
	\]
\end{theorem}

If we allow hyperideal vertices, we no longer need the conditions on the sums of dihedral angles at vertices in the finite-volume version of Andreev's theorem.

\begin{lemma}\label{lem:hyperbolic-to-reflection}
	Let \(\mathcal G\) be a labeled combinatorial cube.
	Let \(P\) be a generalized hyperbolic realization of \(\mathcal G\) in the Klein model of \(\mathbb H^3\), with dihedral angle \(\pi/m_{ij}\) along each edge \(\mathcal G_i\cap\mathcal G_j\).
	The reflections in the six supporting hyperplanes of \(P\) admit a \(\mathcal G\)-compatible reflection pair in \(\CtildeFour(\mathcal G)\).
\end{lemma}

\begin{proof}
	Let \(\langle\cdot,\cdot\rangle\) be the Lorentzian form of signature \((3,1)\) defining the Klein model.
	Choose a lift \(x_0\in V\) of an interior point of \(P\).
	For each \(i\), let \(n_i\) be the unit spacelike normal to the supporting plane corresponding to \(\mathcal G_i\), chosen so that \(\langle x_0,n_i\rangle<0\).
	Set
	\[
	\alpha_i(x)=2\langle x,n_i\rangle,\qquad v_i=n_i,
	\]
	and write \(\mathbf a=(\alpha_i,v_i)_{i=1}^6\).
	Since \(\alpha_i(v_i)=2\) for every \(i\), \(\mathbf a\) is a reflection pair.
	The associated reflection
	\[
	r_i(x)=x-\alpha_i(x)v_i
	=x-2\langle x,n_i\rangle n_i
	\]
	induces the hyperbolic reflection in the supporting plane corresponding to \(\mathcal G_i\).

	The Cartan matrix of \(\mathbf a\) has entries \(c_{ij}=2\langle n_i,n_j\rangle\).
	If \(\mathcal G_i\) and \(\mathcal G_j\) are adjacent, the prescribed dihedral angle gives
	\[
	c_{ij}=c_{ji}=-2\cos\!\left(\frac{\pi}{m_{ij}}\right).
	\]
	Since \(P\) is non-obtuse, Andreev's theorem~\cite[pp.~761--762]{AndreevPlanes1970} implies that the supporting planes corresponding to opposite facets do not intersect in \(\mathbb H^3\).
	These planes are therefore parallel or ultraparallel, and the outward orientations give \(\langle n_i,n_j\rangle\le-1\).
	Hence \(c_{ij}=c_{ji}\le-2\) and \(c_{ij}c_{ji}\ge4\) for opposite facets.
	Thus conditions \textup{(V1)}--\textup{(V4)} hold.

	By our choice of the normals, \(\alpha_i(x_0)<0\) for every \(i\).
	Thus \(x_0\) lies in the interior of \(\widetilde\Delta_{\mathbf a}\).
	Hence condition \textup{(V5)} also holds, and \(\mathbf a\) is \(\mathcal G\)-compatible.
	Lemma~\ref{lem:cube-chamber} therefore implies that \(\mathbf a\in\CtildeFour(\mathcal G)\).
\end{proof}

We now apply Theorem~\ref{thm:andreev} to the Coxeter angle labeling of \(\mathcal G\).

\begin{proposition}\label{prop:andreev-existence}
	Let \(\mathcal G\) be a labeled combinatorial cube.
	If \(\mathcal G\) does not satisfy \(\CO\), then it admits a generalized hyperbolic realization in the Klein model of \(\mathbb H^3\) whose dihedral angle along each edge \(\mathcal G_i\cap\mathcal G_j\) is \(\pi/m_{ij}\).
	Consequently, \(\Cfour(\mathcal G)\ne\varnothing\).
\end{proposition}

\begin{proof}
	We assign to every edge \(\mathcal G_i\cap\mathcal G_j\) of the cube the angle \(\Theta(\mathcal G_i\cap\mathcal G_j)=\pi/m_{ij}\in(0,\pi/2]\).
	By Theorem~\ref{thm:andreev}, it suffices to verify the three prismatic \(4\)-circuit inequalities.
	For \(1\le p<q\le3\), the required inequality for the circuit determined by \(\mathcal O_p\) and \(\mathcal O_q\) is
	\[
	\sum_{i\in\mathcal O_p}
	\sum_{j\in\mathcal O_q}
	\frac{\pi}{m_{ij}}<2\pi.
	\]
	Since the four summands are each at most \(\pi/2\), their sum is at most \(2\pi\).
	The sum equals \(2\pi\) if and only if all four corresponding edge labels are \(2\).
	Therefore the three inequalities in Theorem~\ref{thm:andreev} hold if and only if \(\mathcal G\) fails \(\CO\).

	Since \(\mathcal G\) fails \(\CO\), Theorem~\ref{thm:andreev} gives a generalized hyperbolic realization of \(\mathcal G\) with dihedral angles prescribed by \(\Theta\).
	Lemma~\ref{lem:hyperbolic-to-reflection} gives a reflection pair \(\mathbf a\in\CtildeFour(\mathcal G)\), whose \(\mathcal H\)-orbit defines a point of \(\Cfour(\mathcal G)\).
\end{proof}

We combine Proposition~\ref{prop:strictness}, Lemma~\ref{lem:CO-rank}, and Proposition~\ref{prop:andreev-existence} to obtain the following nonemptiness criterion.

\begin{proposition}\label{prop:empty-criterion}
	Let \(\mathcal G\) be a labeled combinatorial cube with connected Coxeter diagram.
	Then \(\Cfour(\mathcal G)\) is empty if and only if \(\mathcal G\) satisfies \(\CO\).
\end{proposition}

\begin{proof}
	Suppose that \(\mathcal G\) satisfies \(\CO\).
	If \(\Cfour(\mathcal G)\ne\varnothing\), choose \(\mathbf a=(\alpha_i,v_i)_{i=1}^6\in\CtildeFour(\mathcal G)\).
	By Proposition~\ref{prop:strictness}, the associated representation \(\rho_{\mathbf a}\) is strict.
	Lemma~\ref{lem:CO-rank} then gives \(\rank C_{\mathbf a}\ge5\).
	Let \(A\) be the \(6\times4\) matrix with rows \(\alpha_i\), and let \(B\) be the \(4\times6\) matrix with columns \(v_i\).
	Since \(C_{\mathbf a}=AB\), we have \(\rank C_{\mathbf a}\le4\), a contradiction.
	Hence \(\Cfour(\mathcal G)\) is empty.

	The converse follows by contraposition from Proposition~\ref{prop:andreev-existence}.
\end{proof}

\section{Normalized Cartan coordinates}\label{sec:cartan-quotients}

In this section, we identify \(\Cfour(\mathcal G)\) with a normalized Cartan parameter space when \(\SigmaG\) is connected and \(\mathcal G\) fails \(\CO\).
Section~\ref{subsec:cartan-normalization} constructs \(\RcalG\) by spanning-tree normalization and shows that compatible Cartan matrices of rank at most \(4\) arise from reflection pairs.
In Section~\ref{subsec:geometric-cartan-quotient}, we prove that \(\Cfour(\mathcal G)\) is homeomorphic to \(\RcalG\).

\subsection{Cartan correspondence and normalization}\label{subsec:cartan-normalization}

Recall that two Cartan matrices \(C\) and \(C'\) weakly compatible with \(M\) are diagonally equivalent if \(C'=DCD^{-1}\) for some positive diagonal matrix \(D\).
The set of Cartan matrices compatible with \(M\) carries the Euclidean subspace topology.
We equip the set of diagonal equivalence classes with the quotient topology.

\begin{lemma}\label{lem:automatic-v5}
	Let \(\mathcal G\) be a labeled combinatorial cube.
	Assume that \(\SigmaG\) is connected.
	Then \(\piG\) is infinite, irreducible, and non-affine.
	Every reflection pair whose Cartan matrix is compatible with \(M\) satisfies condition \textup{(V5)}.
\end{lemma}

\begin{proof}
	Since \(\SigmaG\) is connected, \(\piG\) is irreducible.
	For each pair of opposite facets, the corresponding standard subgroup is infinite dihedral.
	Hence \(\piG\) is infinite.
	The only irreducible affine Coxeter diagram containing an edge labeled by \(\infty\) is \(\widetilde A_1\), which has two nodes~\cite[Appendix~A, Table~2]{DGKLM}.
	Since \(\SigmaG\) has six nodes and contains such an edge, \(\piG\) is non-affine.

	Every reflection pair whose Cartan matrix is compatible with \(M\) defines a reflection-generated representation of \(\piG\) by \textup{(V1)}--\textup{(V3)}.
	The assertion about \textup{(V5)} now follows from Choi and Seo~\cite[Lemma~2.4]{GeneralizationOfMarquis}.
\end{proof}

\begin{proposition}\label{prop:cartan-correspondence}
	Let \(\mathcal G\) be a labeled combinatorial cube.
	Assume that \(\SigmaG\) is connected.
	Every matrix \(C\) compatible with \(M\) and of rank at most \(4\) is the Cartan matrix of a reflection pair in \(\CtildeFour(\mathcal G)\).
\end{proposition}

\begin{proof}
	Since \(\rank C\le4\), choose a factorization \(C=AB\), where \(A\) is a \(6\times4\) matrix and \(B\) is a \(4\times6\) matrix.
	Let \(\alpha_i\in V^*\) and \(v_i\in V\) be the \(i\)-th row of \(A\) and the \(i\)-th column of \(B\), respectively.
	Since the diagonal entries of \(C=AB\) are \(2\), the family \(\mathbf a=(\alpha_i,v_i)_{i=1}^6\) is a reflection pair with Cartan matrix \(C\).

	The compatibility of \(C\) gives conditions \textup{(V1)}--\textup{(V4)}, and Lemma~\ref{lem:automatic-v5} gives condition \textup{(V5)}.
	Hence \(\mathbf a\) is \(\mathcal G\)-compatible.
	Lemma~\ref{lem:cube-chamber} therefore implies that \(\mathbf a\in\CtildeFour(\mathcal G)\).
\end{proof}

The matrices \(A\) and \(B\) in the proof of Proposition~\ref{prop:cartan-correspondence} represent linear maps determined by the reflection pair.
For an arbitrary reflection pair \(\mathbf a=(\alpha_s,v_s)_{s\in S}\) on \(V\) with Cartan matrix \(C\), define
\[
\begin{aligned}
	A&:V\longrightarrow\mathbb R^S,
	&
	A(x)&=(\alpha_s(x))_{s\in S},\\
	B&:\mathbb R^S\longrightarrow V,
	&
	B((x_s)_{s\in S})&=\sum_{s\in S}x_sv_s.
\end{aligned}
\]
Then \(C=AB\).
With respect to the marking, \(A\) is the \(6\times4\) matrix with rows \(\alpha_i\), and \(B\) is the \(4\times6\) matrix with columns \(v_i\).

\begin{lemma}\label{lem:primal-dual}
	Let \(\mathcal G\) be a labeled combinatorial cube.
	Assume that \(\SigmaG\) is connected.
	Let \(\mathbf a=(\alpha_s,v_s)_{s\in S}\) be a reflection pair on \(V\) whose Cartan matrix \(C\) is compatible with \(M\).
	For each \(s\in S\), define
	\[
	\widehat v_s:V^*\longrightarrow\mathbb R,
	\qquad
	\widehat v_s(\vartheta)=\vartheta(v_s).
	\]
	Then \(\rank A=\rank B=\rank C=4\).
	Moreover, \((\alpha_s)_{s\in S}\) and \((\widehat v_s)_{s\in S}\) define fundamental chambers in \(\mathbb S(V)\) and \(\mathbb S(V^*)\), respectively.
	Both chambers are projective \(3\)-polytopes with the marked face poset of \(\mathcal G\).
\end{lemma}

\begin{proof}
	The compatibility of \(C\) gives conditions \textup{(V1)}--\textup{(V4)} for the reflection pair \(\mathbf a\).
	Lemma~\ref{lem:automatic-v5} gives condition \textup{(V5)}.
	Hence \(\mathbf a\) is \(\mathcal G\)-compatible.
	By Lemma~\ref{lem:cube-chamber}, the fundamental chamber of \(\mathbf a\) is a projective \(3\)-polytope with the marked face poset of \(\mathcal G\), and \(\rank A=4\).

	The dual reflection pair on \(V^*\) is
	\[
	\mathbf a^\vee=(\widehat v_s,\alpha_s)_{s\in S}.
	\]
	Its Cartan matrix is \(C^{\mathsf T}\), which is also compatible with \(M\).
	Lemma~\ref{lem:automatic-v5} gives condition \textup{(V5)} for the dual reflection pair.
	Thus \(\mathbf a^\vee\) is \(\mathcal G\)-compatible.
	By Lemma~\ref{lem:cube-chamber}, the fundamental chamber of \(\mathbf a^\vee\) is a projective \(3\)-polytope with the marked face poset of \(\mathcal G\), and \(\rank B=4\).
	The map \(B:\mathbb R^S\to V\) is surjective and \(A:V\to\mathbb R^S\) is injective.
	Hence \(C=AB\) has rank \(4\).
\end{proof}

For the remainder of this section, assume that \(\SigmaG\) is connected and that \(\mathcal G\) fails \(\CO\).
Proposition~\ref{prop:empty-criterion} gives \(\Cfour(\mathcal G)\ne\varnothing\).
Since \(\mathcal G\) fails \(\CO\), for each \(1\le p<q\le3\) we may choose \(i_{pq}\in\mathcal O_p\) and \(j_{pq}\in\mathcal O_q\) with \(m_{i_{pq}j_{pq}}>2\).
Set \(\varepsilon_{pq}=\{i_{pq},j_{pq}\}\).
These three pairs correspond to distinct edges of \(\mathcal G\) with labels greater than \(2\).
In particular, \(e_+\ge3\).

The selected pairs are edges of the Coxeter diagram with finite labels.
Under the marking, each \(\mathcal O_\ell\) is the \(\infty\)-labeled edge of \(\SigmaG\) joining the two nodes in that opposite pair.
Let \(\mathcal T\subset\SigmaG\) be the subgraph with edge set
\[
E(\mathcal T)
=
\{\mathcal O_1,\mathcal O_2,\mathcal O_3,
\varepsilon_{12},\varepsilon_{13}\}.
\]
The three edges \(\mathcal O_1,\mathcal O_2,\mathcal O_3\) connect the two nodes within each opposite pair, while \(\varepsilon_{12}\) and \(\varepsilon_{13}\) connect the three pairs.
Since \(\mathcal T\) is connected and has six nodes and five edges, it is a spanning tree of \(\SigmaG\).

An arrow \(i\to j\) designates the entry \(c_{ij}\) in row \(i\) and column \(j\).
Orient the edge \(\mathcal O_2\) toward \(i_{23}\) and the edge \(\mathcal O_3\) toward \(j_{23}\).
Choose arbitrary orientations for the remaining three edges of \(\mathcal T\).
Write \(\overrightarrow{\mathcal T}\) for the resulting set of directed edges.

\begin{definition}\label{def:tree-normalization}
	A matrix \(C=(c_{ij})\) compatible with \(M\) is \emph{\(\mathcal T\)-normalized} if
	\[
	c_{ij}=-1
	\qquad
	\text{for every }(i,j)\in\overrightarrow{\mathcal T}.
	\]
\end{definition}

Following the argument of Greene~\cite[Lemma~2.2.1]{Greene2013}, we obtain a \(\mathcal T\)-normalized representative in each diagonal equivalence class of compatible Cartan matrices.
This representative is unique, since connectedness of \(\mathcal T\) forces any positive diagonal matrix preserving the prescribed entries to be scalar.

Before introducing Cartan coordinates, we illustrate the choice of the spanning tree in a concrete example.

\begin{figure}[htbp]
	\centering
	\begin{subfigure}[b]{0.47\textwidth}
		\centering
		\parbox[c][5.8cm][c]{\linewidth}{%
			\centering
			\includegraphics{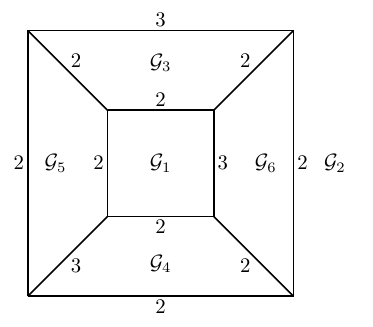}%
		}
		\caption{Schlegel diagram.}
		\label{fig:chl-cu3}
	\end{subfigure}
	\hfill
	\begin{subfigure}[b]{0.47\textwidth}
		\centering
		\parbox[c][5.8cm][c]{\linewidth}{%
			\centering
			\includegraphics{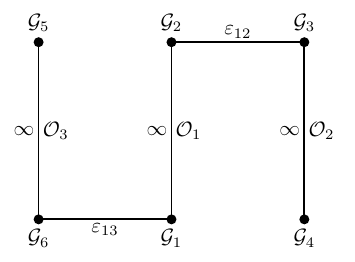}%
		}
		\caption{Spanning tree \(\mathcal T\).}
		\label{fig:cu3-spanning-tree}
	\end{subfigure}
	\caption{The labeled cube and spanning tree in Example~\ref{ex:cu3-spanning-tree}.
		In~\textup{(a)}, \(\mathcal G_2\) is the exterior face.}
	\label{fig:tree-normalization}
\end{figure}

\begin{example}\label{ex:cu3-spanning-tree}
	Consider the labeled cube \texttt{cu3} of Choi, Hodgson, and Lee~\cite[Table~1 and Figure~4]{CHL}.
	Figure~\ref{fig:tree-normalization}\textup{(a)} shows its Schlegel diagram, with the facets relabeled according to our marking convention.
	The three edges labeled by \(3\) give the choices
	\[
	\varepsilon_{12}=\{2,3\},\qquad
	\varepsilon_{13}=\{1,6\},\qquad
	\varepsilon_{23}=\{4,5\}.
	\]
	Figure~\ref{fig:tree-normalization}\textup{(b)} shows the spanning tree \(\mathcal T\), which is the path with successive nodes \(\mathcal G_5,\mathcal G_6,\mathcal G_1,\mathcal G_2,\mathcal G_3,\mathcal G_4\).
\end{example}

For a \(\mathcal T\)-normalized Cartan matrix \(C=(c_{ij})\), set
\[
p_{ij}
=
\mu_{ij}
=
4\cos^2\!\left(\frac{\pi}{m_{ij}}\right)
\in[0,4)
\qquad(2\le m_{ij}<\infty).
\]
These products are fixed by the edge labels.
We denote them by \(p_{ij}\) to distinguish them from the variable opposite products.
For each finite tree edge oriented from \(i\) to \(j\), we have
\[
c_{ij}=-1,
\qquad
c_{ji}=-p_{ij}.
\]
For each edge \(\mathcal O_\ell\) oriented from \(i\) to \(j\), we have
\[
c_{ij}=-1,
\qquad
c_{ji}=-\mu_{ij},
\qquad
\mu_{ij}\ge4.
\]

Orient \(\varepsilon_{23}\) from \(i_{23}\) to \(j_{23}\).
For a finite non-tree edge \(e\) of \(\SigmaG\) with chosen orientation \(i\to j\), set \(q_e=q_{ij}=-c_{ij}>0\).
For \(e=\varepsilon_{23}\), we have
\[
c_{i_{23}j_{23}}=-q_{\varepsilon_{23}},
\qquad
c_{j_{23}i_{23}}=-\frac{p_{i_{23}j_{23}}}{q_{\varepsilon_{23}}}.
\]

Let \(E_{\mathrm{rem}}\) be the set of remaining finite edges of \(\SigmaG\), given by
\[
E_{\mathrm{rem}}
=
\bigl\{\{i,j\}\mid 2<m_{ij}<\infty\bigr\}
\setminus
\{\varepsilon_{12},\varepsilon_{13},\varepsilon_{23}\}.
\]
Since the three removed edges are distinct, we have \(|E_{\mathrm{rem}}|=e_+-3\).
Choose an orientation of every edge in \(E_{\mathrm{rem}}\).
For each edge \(e\in E_{\mathrm{rem}}\) oriented from \(i\) to \(j\), we have
\[
c_{ij}=-q_e,
\qquad
c_{ji}=-\frac{p_{ij}}{q_e}.
\]
We collect the parameters \(q_e\) in the vector
\[
z=(q_e)_{e\in E_{\mathrm{rem}}}
\in(\mathbb R_{>0})^{e_+-3}.
\]
The diagonal entries are \(2\), and \(c_{ij}=0\) whenever \(m_{ij}=2\).

By Proposition~\ref{prop:strictness}, every Coxeter realization of \(\mathcal G\) satisfies \(\mu_{12}>4,\mu_{34}>4,\mu_{56}>4\).
Hence we define the ambient parameter space
\[
\mathcal P_{\mathcal G}
=
(\mathbb R_{>0})^{e_+-3}
\times\mathbb R_{>0}
\times(4,\infty)^3.
\]
We interpret the first factor as a point when \(e_+=3\).
Since \(e_+=12-e_2\), we have
\[
\operatorname{dim}\mathcal P_{\mathcal G}
=(e_+-3)+1+3
=13-e_2.
\]

The formulas for the entries \(c_{ij}\) define a smooth semialgebraic map
\[
\Phi_{\mathcal G}:\mathcal P_{\mathcal G}\longrightarrow M_6(\mathbb R),
\qquad
(z,q_{\varepsilon_{23}},\mu_{12},\mu_{34},\mu_{56})\longmapsto C.
\]
Each scalar parameter is the negative of an entry of \(C\).
Thus \(\Phi_{\mathcal G}^{-1}\) is the restriction of a linear map to \(\Phi_{\mathcal G}(\mathcal P_{\mathcal G})\).
Hence \(\Phi_{\mathcal G}\) is a smooth semialgebraic embedding.

Define
\[
\mathcal D_4=\{C\in M_6(\mathbb R)\mid\rank C\le4\}.
\]
The \emph{normalized Cartan parameter space} is defined by
\[
\RcalG=\Phi_{\mathcal G}^{-1}(\mathcal D_4)\subset\mathcal P_{\mathcal G}.
\]

\subsection{The deformation space in Cartan coordinates}\label{subsec:geometric-cartan-quotient}

We now identify \(\Cfour(\mathcal G)\) with the normalized Cartan parameter space \(\RcalG\).
Let \(\pi_{\mathrm{geom}}:\CtildeFour(\mathcal G)\to\Cfour(\mathcal G)\) denote the quotient map for the action of \(\mathcal H\).

\begin{proposition}\label{prop:geometric-cartan-quotient}
	Let \(\mathcal G\) be a labeled combinatorial cube.
	Assume that \(\SigmaG\) is connected and that \(\mathcal G\) fails \(\CO\).
	Let \(\mathcal T\) be the oriented spanning tree fixed in Section~\ref{subsec:cartan-normalization}.
	For \(\mathbf a\in\CtildeFour(\mathcal G)\), let \(C_{\mathbf a,\mathcal T}\) denote the unique \(\mathcal T\)-normalized Cartan matrix diagonally equivalent to \(C_{\mathbf a}\).
	The assignment
	\[
	\begin{aligned}
		\Psi_{\mathcal G}:\Cfour(\mathcal G)&\longrightarrow\RcalG,\\
		\Psi_{\mathcal G}\bigl(\pi_{\mathrm{geom}}(\mathbf a)\bigr)&=\Phi_{\mathcal G}^{-1}(C_{\mathbf a,\mathcal T})
	\end{aligned}
	\]
	defines a homeomorphism.
	There is a global continuous semialgebraic map
	\[
	s_{\mathcal G}:\RcalG\longrightarrow\CtildeFour(\mathcal G)
	\quad\text{such that}\quad
	\pi_{\mathrm{geom}}\circ s_{\mathcal G}=\Psi_{\mathcal G}^{-1}.
	\]
\end{proposition}

\begin{proof}
	For \(\mathbf a\in\widetilde{\mathcal C}(\mathcal G)\), we have \(\operatorname{rank}C_{\mathbf a,\mathcal T}=\operatorname{rank}C_{\mathbf a}\le4\) since \(C_{\mathbf a}=AB\).
	By Proposition~\ref{prop:strictness}, all three opposite products exceed \(4\).
	Hence \(C_{\mathbf a,\mathcal T}\in\Phi_{\mathcal G}(\mathcal R_{\mathcal G})\).
	After fixing the diagonal scaling factor at one node to \(1\), we obtain the remaining factors recursively as products and quotients of the positive numbers \(-c_{ij}\) along \(\mathcal T\).
	Tree normalization is therefore continuous, and so is the map \(\mathbf a\mapsto\Phi_{\mathcal G}^{-1}(C_{\mathbf a,\mathcal T})\).
	Reflection pairs in the same \(\mathcal H\)-orbit have diagonally equivalent Cartan matrices.
	By uniqueness of the normalized representative, \(\Psi_{\mathcal G}\) is well defined.
	Since \(\pi_{\mathrm{geom}}\) is a quotient map, \(\Psi_{\mathcal G}\) is continuous.

	Fix \(\mathbf p\in\RcalG\) and put \(C=\Phi_{\mathcal G}(\mathbf p)\).
	By Proposition~\ref{prop:cartan-correspondence}, there exists a reflection pair in \(\CtildeFour(\mathcal G)\) with Cartan matrix \(C\).
	Let \(\mathbf a=(\alpha_i,v_i)_{i=1}^6\) be any such pair, and write \(C=AB\).
	Set \(I=(1,2,3,5)\).
	We show that \(C_{I,I}\) is invertible.
	By Lemma~\ref{lem:primal-dual}, \(P_{\mathbf a}\) and the fundamental chamber of the dual reflection pair are marked cubes.
	Consider the vertex of \(P_{\mathbf a}\) corresponding to \(\mathcal G_1\cap\mathcal G_3\cap\mathcal G_5\).
	The covectors \(\alpha_1,\alpha_3,\alpha_5\) are linearly independent and vanish on a nonzero vector \(u\) representing this vertex.
	Since \(\mathcal G_2\) is opposite \(\mathcal G_1\), we have \(\alpha_2(u)<0\).
	Hence \(A_{I,*}\) is invertible.
	The same argument for the fundamental chamber of the dual reflection pair shows that \(B_{*,I}\) is invertible.
	Hence \(C_{I,I}=A_{I,*}B_{*,I}\) is invertible.

	Define
	\[
	A_C=C_{*,I},
	\qquad
	B_C=C_{I,I}^{-1}C_{I,*}.
	\]
	Writing \(B_I=B_{*,I}\), we obtain
	\[
	A_C=AB_I,
	\qquad
	B_C=B_I^{-1}B.
	\]
	We define the reflection pair
	\[
	s_{\mathcal G}(\mathbf p)
	=\bigl((A_C)_{i,*},(B_C)_{*,i}\bigr)_{i=1}^6.
	\]
	Let \(\tau=|\det B_I|^{1/4}>0\) and \(g=\tau B_I^{-1}\in\SLpm{4}\).
	The element \(\bigl(g,(\tau)_{s\in S}\bigr)\in\mathcal H\) sends \(\mathbf a\) to \(s_{\mathcal G}(\mathbf p)\).
	Hence \(s_{\mathcal G}(\mathbf p)\in\CtildeFour(\mathcal G)\).
	The entries of \(A_C\) and \(B_C\) are rational functions of the entries of \(C\).
	Since \(\Phi_{\mathcal G}\) is continuous and semialgebraic, so is \(s_{\mathcal G}\).

	Since \(A_CB_C=C\) and \(C\) is \(\mathcal T\)-normalized, we have
	\[
	\Psi_{\mathcal G}\circ\pi_{\mathrm{geom}}\circ s_{\mathcal G}
	=
	\operatorname{id}_{\RcalG}.
	\]
	For \(x\in\Cfour(\mathcal G)\), choose a representative \(\mathbf a\in\CtildeFour(\mathcal G)\) whose Cartan matrix is \(\mathcal T\)-normalized.
	Set \(\mathbf p=\Psi_{\mathcal G}(x)\).
	By the construction of \(s_{\mathcal G}\), the reflection pairs \(\mathbf a\) and \(s_{\mathcal G}(\mathbf p)\) lie in the same \(\mathcal H\)-orbit.
	Hence
	\[
	\pi_{\mathrm{geom}}\bigl(s_{\mathcal G}(\Psi_{\mathcal G}(x))\bigr)=x.
	\]
	The continuous maps \(\Psi_{\mathcal G}\) and \(\pi_{\mathrm{geom}}\circ s_{\mathcal G}\) are therefore inverses, proving both assertions.
\end{proof}

We transport the semialgebraic structure of \(\RcalG\) to \(\Cfour(\mathcal G)\) through \(\Psi_{\mathcal G}\).
Once \(\RcalG\) is shown to be smooth in Section~\ref{sec:transversality}, we also transport its smooth structure through \(\Psi_{\mathcal G}\).

\section{Transversality and smoothness}\label{sec:transversality}

Throughout this section, assume that \(\SigmaG\) is connected and that \(\mathcal G\) fails \(\CO\).
We prove that \(\Phi_{\mathcal G}\) is transverse to the rank-four stratum of \(\mathcal D_4\) at every point of \(\RcalG\).
We then deduce that \(\RcalG\) and \(\Cfour(\mathcal G)\) are smooth semialgebraic manifolds of dimension \(9-e_2\).

\begin{lemma}\label{lem:positive-kernel-relations}
	Let \(\mathcal G\) be a labeled combinatorial cube.
	Assume that \(\SigmaG\) is connected and that \(\mathcal G\) does not satisfy \(\CO\).
	Let \(\mathbf p\in\RcalG\) and set \(C=\Phi_{\mathcal G}(\mathbf p)\).
	Set \(\mathcal L_C=\ker C^{\mathsf T}\) and \(\mathcal K_C=\ker C\).
	For each \(s\in S\), let \(\ell_s\) and \(\kappa_s\) be the restrictions of the coordinate functional \(\mathbf x\mapsto x_s\) to \(\mathcal L_C\) and \(\mathcal K_C\), respectively.
	If \(S_0\subset S\) contains exactly one facet from each opposite facet pair, then
	\[
	0\in\Int\operatorname{conv}\{\ell_s\mid s\in S_0\}
	\quad\text{and}\quad
	0\in\Int\operatorname{conv}\{\kappa_s\mid s\in S_0\}.
	\]
	The interiors are taken in \(\mathcal L_C^*\) and \(\mathcal K_C^*\), respectively.
	In particular, any two members of either triple are linearly independent.
\end{lemma}

\begin{proof}
	By Proposition~\ref{prop:cartan-correspondence}, choose a reflection pair \(\mathbf a=(\alpha_s,v_s)_{s\in S}\) with Cartan matrix \(C=AB\).
	Lemma~\ref{lem:primal-dual} gives \(\rank A=\rank B=\rank C=4\) and shows that the fundamental chambers of \(\mathbf a\) and its dual reflection pair are marked cubes.
	Thus the spaces \(\mathcal L_C=\ker A^{\mathsf T}\) and \(\mathcal K_C=\ker B\) are two-dimensional.

	Set \(S_0^c=S\setminus S_0\).
	The three facets of \(P_{\mathbf a}\) corresponding to \(S_0^c\) meet at a vertex.
	Since \(P_{\mathbf a}\) is simple, the covectors \((\alpha_t)_{t\in S_0^c}\) are linearly independent.
	Choose a nonzero vector \(x\) representing this vertex.
	Then
	\[
	\alpha_t(x)=0
	\quad(t\in S_0^c),
	\qquad
	\alpha_s(x)<0
	\quad(s\in S_0).
	\]
	Since \(Ax\) is orthogonal to \(\mathcal L_C\), we obtain the positive relation
	\[
	\sum_{s\in S_0}\bigl(-\alpha_s(x)\bigr)\ell_s=0
	\quad\text{in }\mathcal L_C^*.
	\]

	If \(\mathbf u=(u_s)_{s\in S}\in\mathcal L_C\) satisfies \(u_s=0\) for every \(s\in S_0\), then
	\[
	0=A^{\mathsf T}\mathbf u
	=\sum_{t\in S_0^c}u_t\alpha_t.
	\]
	Since the covectors \((\alpha_t)_{t\in S_0^c}\) are linearly independent, we have \(\mathbf u=0\).
	Thus the functionals \((\ell_s)_{s\in S_0}\) span \(\mathcal L_C^*\).
	The relation with positive coefficients \(-\alpha_s(x)\) shows that \(0\) lies in the interior of \(\operatorname{conv}\{\ell_s\mid s\in S_0\}\).

	For the dual reflection pair, we have \(C^{\mathsf T}=B^{\mathsf T}A^{\mathsf T}\) and \(\ker B=\mathcal K_C\).
	By the same argument, we have \(0\in\Int\operatorname{conv}\{\kappa_s\mid s\in S_0\}\).
	Both \(\mathcal L_C^*\) and \(\mathcal K_C^*\) are two-dimensional.
	Since \(0\) lies in the interior of each convex hull, \(\ell_s,\ell_t\) are linearly independent for distinct \(s,t\in S_0\).
	The same holds for \(\kappa_s,\kappa_t\).
\end{proof}

\begin{lemma}\label{lem:normal-space}
	Let \(\mathcal G\) be a labeled combinatorial cube.
	Assume that \(\SigmaG\) is connected and that \(\mathcal G\) does not satisfy \(\CO\).
	Let \(\mathbf p\in\RcalG\) and set \(C=\Phi_{\mathcal G}(\mathbf p)\).
	Let \(\mathcal L_C,\mathcal K_C,\ell_s,\kappa_s\) be as in Lemma~\ref{lem:positive-kernel-relations}.
	For \(s,t\in S\), let \(E_{st}\) be the matrix with \(1\) in the \((s,t)\)-entry and \(0\) elsewhere.
	Define the linear map
	\[
	\nu_C:M_6(\mathbb R)\longrightarrow\mathcal L_C^*\otimes\mathcal K_C^*,
	\qquad
	\nu_C(\dot C)(\mathbf x,\mathbf y)=\mathbf x^{\mathsf T}\dot C\mathbf y
	\quad(\mathbf x\in\mathcal L_C,\ \mathbf y\in\mathcal K_C).
	\]
	Then \(\mathcal D_4\) is smooth at \(C\), with codimension \(4\) in \(M_6(\mathbb R)\).
	The map \(\nu_C\) induces an isomorphism
	\[
	M_6(\mathbb R)/T_C\mathcal D_4
	\longrightarrow
	\mathcal L_C^*\otimes\mathcal K_C^*.
	\]
	Moreover, \(\nu_C(E_{st})=\ell_s\otimes\kappa_t\) for all \(s,t\in S\).
\end{lemma}

\begin{proof}
	By Proposition~\ref{prop:cartan-correspondence} and Lemma~\ref{lem:primal-dual}, \(C\) has rank \(4\).
	Choose orthonormal bases adapted to \(\mathcal K_C^\perp\oplus\mathcal K_C\) in the domain of \(C\)	and \(\mathcal L_C^\perp\oplus\mathcal L_C\) in its codomain.
	Since \(\ker C=\mathcal K_C\) and \(\operatorname{im}C=\mathcal L_C^\perp\), \(C\) is represented in these bases by
	\[
	\begin{pmatrix}
		D&0\\
		0&0
	\end{pmatrix},
	\qquad
	D\in\operatorname{GL}(4,\mathbb R).
	\]

	Let \(X\in M_6(\mathbb R)\) be sufficiently close to \(C\).
	Write \(X=(X_{ij})_{i,j=1}^2\) in block form with respect to these bases.
	The block \(X_{11}\) is invertible.
	By the Schur complement formula, we have
	\[
	X\in\mathcal D_4
	\quad\Longleftrightarrow\quad
	X_{22}-X_{21}X_{11}^{-1}X_{12}=0.
	\]
	On \(\mathcal D_4\) near \(C\), the \(2\times2\) block \(X_{22}\) is a smooth function of \(X_{11},X_{12},X_{21}\).
	Hence \(\mathcal D_4\) is smooth at \(C\) with codimension \(4\).
	The off-diagonal blocks of \(C\) vanish.
	Differentiating \(X_{22}-X_{21}X_{11}^{-1}X_{12}\) at \(C\) in the direction \(\dot C\), we obtain \(\dot C_{22}\).
	Therefore
	\[
	T_C\mathcal D_4
	=
	\{\dot C\in M_6(\mathbb R):\dot C_{22}=0\}.
	\]

	In the chosen orthonormal bases, the bilinear form \(\nu_C(\dot C)\) is represented by \(\dot C_{22}\).
	Hence \(\nu_C\) is surjective and \(\ker\nu_C=T_C\mathcal D_4\), which proves the claimed isomorphism.

	Finally, in the original coordinates, \(\mathbf x^{\mathsf T}E_{st}\mathbf y=x_s y_t\) for \(\mathbf x\in\mathcal L_C\) and \(\mathbf y\in\mathcal K_C\).
	Thus \(\nu_C(E_{st})=\ell_s\otimes\kappa_t\) for all \(s,t\in S\).
\end{proof}

\begin{proposition}\label{prop:normal-derivative}
	Let \(\mathcal G\) be a labeled combinatorial cube.
	Assume that \(\SigmaG\) is connected and that \(\mathcal G\) does not satisfy \(\CO\).
	Let \(\mathbf p\in\RcalG\) and set \(C=\Phi_{\mathcal G}(\mathbf p)\).
	Let \(\mathcal L_C,\mathcal K_C,\nu_C\) be as in Lemma~\ref{lem:normal-space}.
	The restriction of \(\nu_C\circ D_{\mathbf p}\Phi_{\mathcal G}\) to the subspace
	\[
	\operatorname{span}\left\{
	\frac{\partial}{\partial\mu_{12}},
	\frac{\partial}{\partial\mu_{34}},
	\frac{\partial}{\partial\mu_{56}},
	\frac{\partial}{\partial q_{\varepsilon_{23}}}
	\right\}
	\subset T_{\mathbf p}\mathcal P_{\mathcal G}
	\]
	is an isomorphism onto \(\mathcal L_C^*\otimes\mathcal K_C^*\).
	Consequently, \(\Phi_{\mathcal G}\) is transverse to the rank-four stratum of \(\mathcal D_4\) at \(\mathbf p\).
\end{proposition}

\begin{proof}
	Consider the images of the four coordinate vectors in the statement under \(\nu_C\circ D_{\mathbf p}\Phi_{\mathcal G}\).
	Applying the same permutation to the row and column indices preserves linear independence of these images.
	We may therefore permute the indices within each opposite pair so that the oriented edges \(\mathcal O_1,\mathcal O_2,\mathcal O_3\) end at \(1,3,5\), respectively.
	Then \(\varepsilon_{23}\) is oriented from \(3\) to \(5\), and \(q_{\varepsilon_{23}}=q_{35}\).
	The normalization in Section~\ref{subsec:cartan-normalization} gives \(c_{21}=c_{43}=c_{65}=-1\), \(c_{12}=-\mu_{12}\), \(c_{34}=-\mu_{34}\), and \(c_{56}=-\mu_{56}\).
	For \(\varepsilon_{23}\), we have \(c_{35}=-q_{35}\) and \(c_{53}=-p_{35}/q_{35}\).

	Set \(\sigma=p_{35}/q_{35}^2>0\).
	By Lemma~\ref{lem:normal-space}, the map \(\nu_C\circ D_{\mathbf p}\Phi_{\mathcal G}\) sends the four coordinate vectors in the statement to \(-T_1,-T_2,-T_3,T_4\), respectively, where
	\[
	\begin{aligned}
		T_1&=\ell_1\otimes\kappa_2,\\
		T_2&=\ell_3\otimes\kappa_4,\\
		T_3&=\ell_5\otimes\kappa_6,\\
		T_4&=-\ell_3\otimes\kappa_5
		+\sigma\ell_5\otimes\kappa_3.
	\end{aligned}
	\]
	It suffices to show that \(T_1,T_2,T_3,T_4\) are linearly independent.

	We apply Lemma~\ref{lem:positive-kernel-relations} to \(\{1,3,5\}\), \(\{2,3,6\}\), and \(\{2,4,5\}\).
	We obtain strictly positive coefficients such that
	\[
	\begin{aligned}
		\ell_5&=-a_1\ell_1-a_2\ell_3,\\
		\kappa_3&=-b_1\kappa_2-b_2\kappa_6,\\
		\kappa_5&=-c_1\kappa_2-c_2\kappa_4.
	\end{aligned}
	\]

	Set \(T_0=\ell_3\otimes\kappa_2\).
	We first show that \(T_1,T_2,T_3,T_0\) form a basis of \(\mathcal L_C^*\otimes\mathcal K_C^*\).
	Since \(\ell_1,\ell_3\) are linearly independent, choose a linear functional \(f\) on \(\mathcal L_C^*\) with \(f(\ell_1)=1\) and \(f(\ell_3)=0\).
	Apply \(f\) to the first tensor factor in a linear relation among \(T_1,T_2,T_3,T_0\).
	We obtain a linear relation between \(\kappa_2\) and \(-a_1\kappa_6\).
	By Lemma~\ref{lem:positive-kernel-relations}, \(\kappa_2\) and \(\kappa_6\) are linearly independent.
	Since \(a_1>0\), the coefficients of \(T_1\) and \(T_3\) in the original relation vanish.
	The remaining coefficients vanish because \(\ell_3\ne0\) and \(\kappa_2,\kappa_4\) are linearly independent.

	Substituting the formulas for \(\ell_5,\kappa_3,\kappa_5\) into the definition of \(T_4\), we obtain
	\[
	T_4
	=\sigma a_1b_1T_1
	+c_2T_2
	-\sigma b_2T_3
	+(c_1+\sigma a_2b_1)T_0.
	\]
	Since the coefficient of \(T_0\) is strictly positive, we have \(T_4\notin\operatorname{span}\{T_1,T_2,T_3\}\).
	Hence \(T_1,T_2,T_3,T_4\) form a basis of \(\mathcal L_C^*\otimes\mathcal K_C^*\).
	Thus \(\nu_C\circ D_{\mathbf p}\Phi_{\mathcal G}\) maps
	\[
	\operatorname{span}\left\{
	\frac{\partial}{\partial\mu_{12}},
	\frac{\partial}{\partial\mu_{34}},
	\frac{\partial}{\partial\mu_{56}},
	\frac{\partial}{\partial q_{\varepsilon_{23}}}
	\right\}
	\]
	isomorphically onto \(\mathcal L_C^*\otimes\mathcal K_C^*\).
	The transversality assertion follows from Lemma~\ref{lem:normal-space}.
\end{proof}

\begin{corollary}\label{cor:smooth-reflection-spaces}
	Let \(\mathcal G\) be a labeled combinatorial cube.
	Assume that \(\SigmaG\) is connected and that \(\mathcal G\) does not satisfy \(\CO\).
	Then \(\RcalG\) is a nonempty smooth semialgebraic manifold of dimension \(9-e_2\).
	Consequently, \(\Cfour(\mathcal G)\) is a nonempty smooth semialgebraic manifold of dimension \(9-e_2\).
\end{corollary}

\begin{proof}
	By Proposition~\ref{prop:andreev-existence}, \(\Cfour(\mathcal G)\ne\varnothing\).
	By the homeomorphism in Proposition~\ref{prop:geometric-cartan-quotient}, we have \(\RcalG\ne\varnothing\).

	The \(5\times5\) minors define \(\mathcal D_4\) as an algebraic set.
	Since \(\Phi_{\mathcal G}\) is semialgebraic, \(\RcalG=\Phi_{\mathcal G}^{-1}(\mathcal D_4)\) is semialgebraic~\cite[Proposition~2.2.7]{BCR}.
	By Lemma~\ref{lem:normal-space}, \(\mathcal D_4\) is smooth of codimension \(4\)	at every point of \(\Phi_{\mathcal G}(\RcalG)\).
	By Proposition~\ref{prop:normal-derivative}, \(\RcalG\) is a smooth submanifold of codimension \(4\) in \(\mathcal P_{\mathcal G}\).
	Since \(\operatorname{dim}\mathcal P_{\mathcal G}=13-e_2\), we obtain \(\operatorname{dim}\RcalG=(13-e_2)-4=9-e_2\).
	The same conclusion holds for \(\Cfour(\mathcal G)\) with the smooth and semialgebraic structures induced by \(\Psi_{\mathcal G}\).
\end{proof}

\section{The deformation space as an open cell}\label{sec:global-cells}

In this section, we prove Theorem~\ref{thm:main}\textup{(ii)} by constructing global coordinates on \(\Cfour(\mathcal G)\).
In Section~\ref{subsec:cube-normalized-kernel}, we define normalized positive weights using the left kernels of compatible Cartan matrices of rank four.
We also prove that these weights determine each matrix up to positive diagonal conjugation.
Section~\ref{subsec:cube-block-reconstruction} then reconstructs these weights from their facet sums together with one real parameter for each graph whose underlying undirected graph contains a cycle.
Finally, in Section~\ref{subsec:cube-margin-domain}, we prove that the parameter domain is homeomorphic to \(\mathbb R^{9-e_2}\).

\begin{theorem}\label{thm:global-cells}
	Let \(\mathcal G\) be a labeled combinatorial cube.
	Assume that its Coxeter diagram \(\SigmaG\) is connected and that \(\mathcal G\) does not satisfy \(\CO\).
	Let \(e_2\) be the number of edges of \(\mathcal G\) labeled by \(2\).
	Then \(\Cfour(\mathcal G)\) is homeomorphic to \(\mathbb R^{9-e_2}\).
\end{theorem}

\subsection{Normalization of the left kernel}\label{subsec:cube-normalized-kernel}

Throughout this section, we assume the hypotheses of Theorem~\ref{thm:global-cells}.
By Proposition~\ref{prop:cartan-correspondence} and Lemma~\ref{lem:primal-dual}, every compatible Cartan matrix has rank at least four.
Moreover, by Proposition~\ref{prop:geometric-cartan-quotient}, the space \(\Cfour(\mathcal G)\) is homeomorphic to the quotient of the set of compatible Cartan matrices of rank four under positive diagonal conjugation.

For a rank-four compatible Cartan matrix \(C=(c_{ij})\), let \(\mathbf L\) be a \(6\times2\) matrix whose columns form a basis of \(\ker C^{\mathsf T}\).
For each facet index \(i\), let \(\ell_i\) denote the \(i\)-th row of \(\mathbf L\).
In the chosen basis, this row represents the functional \(\mathbf x\mapsto x_i\) on \(\ker C^{\mathsf T}\).
Let \(D\) be a positive diagonal matrix such that \(DCD^{-1}\) is \(\mathcal T\)-normalized.
Then
\[
\ker\bigl((DCD^{-1})^{\mathsf T}\bigr)
=
D^{-1}\ker C^{\mathsf T}.
\]
Thus the columns of \(D^{-1}\mathbf L\) form a basis of this kernel.
Each row of \(D^{-1}\mathbf L\) is a positive multiple of the corresponding row of \(\mathbf L\).
Let \(i_a\in\mathcal O_a\) for \(a=1,2,3\).
By Lemma~\ref{lem:positive-kernel-relations}, applied to \(DCD^{-1}\), the vectors \(\ell_{i_1},\ell_{i_2},\ell_{i_3}\) span \(\mathbb R^2\) and satisfy a linear relation with positive coefficients.
Any two of \(\ell_{i_1},\ell_{i_2},\ell_{i_3}\) are linearly independent.

Throughout this section, we read the index \(a\in\{1,2,3\}\) cyclically.
For each \(a\), write \(\mathcal O_a=\{i_a^+,i_a^-\}\).
Let \(G_a\) be the directed bipartite graph with vertex classes \(\mathcal O_a\) and \(\mathcal O_{a+1}\).
For \(i\in\mathcal O_a\) and \(j\in\mathcal O_{a+1}\), include the edge \(e:i\to j\) exactly when \(m_{ij}>2\).
We assign to each such edge \(e:i\to j\) the weight \(p_e=p_{ij}\in[1,4)\).
Since \(\mathcal G\) does not satisfy \(\CO\), each \(G_a\) has at least one edge.

Let \((i,j,k)\in\mathcal O_1\times\mathcal O_2\times\mathcal O_3\).
There exist \(u,v>0\) such that \(\ell_k=-u\ell_i-v\ell_j\).
Moreover,
\[
\begin{aligned}
	\det(\ell_k,\ell_j)
	&=u\det(\ell_j,\ell_i),\\
	\det(\ell_i,\ell_k)
	&=v\det(\ell_j,\ell_i).
\end{aligned}
\]
Since \(u,v>0\), the three determinants are nonzero and have the same sign.
We can pass from any triple in \(\mathcal O_1\times\mathcal O_2\times\mathcal O_3\) to any other by changing one index at a time.
At each step, one of the three determinants remains unchanged.
The common sign therefore remains unchanged as well.
Hence the sign is the same for every triple.
We can reverse the common sign by swapping the two columns of \(\mathbf L\).
We may therefore assume that
\[
\det(\ell_j,\ell_i)>0
\qquad
\bigl(i\in\mathcal O_a,\ j\in\mathcal O_{a+1},\ a=1,2,3\bigr).
\]

For each \(i\in\mathcal O_a\), let \(\bar i\) denote the other element of \(\mathcal O_a\), so that \(\mathcal O_a=\{i,\bar i\}\).
To each edge \(e:i\to j\), we associate the unnormalized weights
\[
\widehat x_e=-c_{ij}\det(\ell_{\bar j},\ell_i),
\qquad
\widehat y_e=-c_{ji}\det(\ell_j,\ell_{\bar i}).
\]
Since \(c_{ij},c_{ji}<0\) and both determinants are positive, we have \(\widehat x_e,\widehat y_e>0\).
Since \(C^{\mathsf T}\mathbf L=0\), we have
\[
2\ell_j+\sum_{r\ne j}c_{rj}\ell_r=0.
\]
We apply the functional \(v\mapsto\det(\ell_{\bar j},v)\) to this equation.
The term with \(r=\bar j\) vanishes because \(\det(\ell_{\bar j},\ell_{\bar j})=0\).
The terms with \(m_{rj}=2\) vanish because \(c_{rj}=0\).
For an outgoing edge \(e:j\to r\), we have \(c_{rj}\det(\ell_{\bar j},\ell_r)=\widehat y_e\), since interchanging the two rows reverses the sign of the determinant.
Hence
\begin{equation}\label{eq:global-weight-balances}
	2\det(\ell_{\bar j},\ell_j)
	=\sum_{e\text{ ends at }j}\widehat x_e-\sum_{e\text{ starts at }j}\widehat y_e.
\end{equation}

For \(a=1,2,3\), we define
\[
T_a:=\sum_{e\text{ ends in }\mathcal O_a}\widehat x_e
=\sum_{e\text{ starts in }\mathcal O_a}\widehat y_e.
\]
We verify the second equality by adding~\eqref{eq:global-weight-balances} for \(j=i_a^+\) and \(j=i_a^-\).
The left-hand sides cancel because \(\det(\ell_{i_a^-},\ell_{i_a^+})=-\det(\ell_{i_a^+},\ell_{i_a^-})\).
The edges ending in \(\mathcal O_a\) are precisely the edges of \(G_{a-1}\).
Since \(G_{a-1}\) has at least one edge and all weights \(\widehat x_e\) are positive, we have \(T_a>0\).

Under the positive diagonal rescaling
\[
\ell_i\longmapsto g_i\ell_i,
\qquad
c_{ij}\longmapsto\frac{g_j}{g_i}c_{ij},
\qquad g_i>0,
\]
the weights and their sums transform by
\[
\begin{aligned}
	\widehat x_e&\longmapsto g_jg_{\bar j}\widehat x_e,\\
	\widehat y_e&\longmapsto g_ig_{\bar i}\widehat y_e,\\
	T_a&\longmapsto g_{i_a^+}g_{i_a^-}T_a.
\end{aligned}
\]
If we replace \(\mathbf L\) by \(\mathbf LQ\) with \(\det Q>0\), then \(\widehat x_e,\widehat y_e,T_a\) are all multiplied by \(\det Q\).

\begin{definition}\label{def:global-normalized-edge-weights}
	For each \(a\in\{1,2,3\}\) and each edge \(e\) of \(G_a\), we define the \emph{normalized edge weights} by
	\[
	x_e=\frac{\widehat x_e}{T_{a+1}},
	\qquad
	y_e=\frac{\widehat y_e}{T_a}.
	\]
	For each facet index \(i\), we define the \emph{facet sums} by
	\[
	I_i=\sum_{e\text{ ends at }i}x_e,
	\qquad
	O_i=\sum_{e\text{ starts at }i}y_e.
	\]
	We set \(d_a=(I_{i_a^+}-O_{i_a^+})/2\).
\end{definition}

Let \(E(G_a)\) denote the edge set of \(G_a\).
For each \(a\), the normalized weights satisfy
\[
\sum_{e\in E(G_a)}x_e
=
\sum_{e\in E(G_a)}y_e
=1.
\]
The normalized weights \(x_e,y_e\) are unchanged under positive diagonal conjugation and under a change of basis \(\mathbf L\mapsto\mathbf LQ\) with \(\det Q>0\).
Thus \(x_e,y_e\) depend only on the positive diagonal conjugacy class of \(C\).

We normalize the sums \(T_a\) to \(1\) by a positive diagonal rescaling with \(g_{i_a^+}g_{i_a^-}=T_a^{-1}\).
Then \(\widehat x_e=x_e\) and \(\widehat y_e=y_e\).
The sums \(T_a\) remain \(1\) under further positive diagonal rescaling with \(g_i g_{\bar i}=1\).

For every \(a\), the facet sums satisfy
\[
I_{i_a^+}+I_{i_a^-}=O_{i_a^+}+O_{i_a^-}=1.
\]
We obtain \(\det(\ell_{i_a^-},\ell_{i_a^+})=d_a\) from~\eqref{eq:global-weight-balances} with \(j=i_a^+\).

Fix the reference vectors
\[
w_1=(1,0),\qquad w_2=(0,-1),\qquad w_3=(-1,1).
\]
These vectors satisfy \(w_1+w_2+w_3=0\) and \(\det(w_{a+1},w_a)=1\) for every \(a\).
For a further rescaling, we choose positive factors \(g_{i_1^+},g_{i_2^+},g_{i_3^+}\) satisfying
\[
\sum_{a=1}^3g_{i_a^+}\ell_{i_a^+}=0,
\qquad
g_{i_1^+}g_{i_2^+}\det(\ell_{i_2^+},\ell_{i_1^+})=1.
\]
The first equation determines the factors \(g_{i_a^+}\) up to multiplication by a common positive scalar.
The second equation fixes the common scalar uniquely.
Set \(g_{i_a^-}=g_{i_a^+}^{-1}\) for each \(a\).
We apply the positive diagonal rescaling with factors \(g_i\).
Since \(g_i g_{\bar i}=1\), \(\widehat x_e,\widehat y_e,T_a\) are unchanged.

After the rescaling,
\[
\det(\ell_{i_2^+},\ell_{i_1^+})
=
\det(w_2,w_1)
=1.
\]
Thus there is a unique \(Q\in\mathrm{SL}(2,\mathbb R)\) such that
\[
\ell_{i_1^+}Q=w_1,
\qquad
\ell_{i_2^+}Q=w_2.
\]
We also have \(\ell_{i_3^+}Q=w_3\), since \(\ell_{i_3^+}=-\ell_{i_1^+}-\ell_{i_2^+}\) and \(w_3=-w_1-w_2\).
We replace \(\mathbf L\) by \(\mathbf LQ\), so that \(\ell_{i_a^+}=w_a\).
Since \(\det Q=1\), the weights \(\widehat x_e,\widehat y_e\) remain unchanged and \(T_a=1\) still holds.

For each \(a\), define
\[
m_a=\det(w_{a+1},\ell_{i_a^-})>0,
\qquad
n_a=\det(\ell_{i_a^-},w_{a-1})>0.
\]
Since \(w_{a-1}=-w_a-w_{a+1}\), we have
\[
m_a-n_a
=
\det(\ell_{i_a^-},w_a)
=
d_a.
\]
Using \(\det(w_{a+1},w_a)=1\), we also obtain
\[
\ell_{i_a^-}=m_aw_a+d_aw_{a+1}.
\]
Thus the rows of \(\mathbf L\) have the form
\[
\begin{pmatrix}
	\ell_{i_1^+}\\
	\ell_{i_1^-}\\
	\ell_{i_2^+}\\
	\ell_{i_2^-}\\
	\ell_{i_3^+}\\
	\ell_{i_3^-}
\end{pmatrix}
=
\begin{pmatrix}
	1&0\\
	m_1&-d_1\\
	0&-1\\
	-d_2&-n_2\\
	-1&1\\
	-n_3&m_3
\end{pmatrix}.
\]

Set \(K_a=m_an_{a+1}\) and \(H_a=K_a+d_ad_{a+1}\).
We order the rows by \(i_a^+,i_a^-\) and the columns by \(i_{a+1}^+,i_{a+1}^-\).
Then
\begin{equation}\label{eq:global-determinant-matrix}
	\bigl(\det(\ell_j,\ell_i)\bigr)_{i\in\mathcal O_a,\,j\in\mathcal O_{a+1}}
	=\begin{pmatrix}1&n_{a+1}\\m_a&H_a\end{pmatrix}.
\end{equation}
Since all four entries are positive, we have \(K_a>0\) and \(H_a>0\).

For an edge \(e:i\to j\) of \(G_a\), we have
\begin{equation}\label{eq:global-block-products}
	\begin{aligned}
		x_e y_e
		&=p_e\det(\ell_{\bar j},\ell_i)\det(\ell_j,\ell_{\bar i})\\
		&=\begin{cases}
			p_eK_a & \text{if the sign labels of \(i\) and \(j\) agree},\\
			p_eH_a & \text{if the sign labels of \(i\) and \(j\) differ}.
		\end{cases}
	\end{aligned}
\end{equation}

\begin{lemma}\label{lem:global-kernel-reconstruction}
	Let \(x_e,y_e>0\) be weights on the edges of \(G_1,G_2,G_3\).
	Assume that, for each \(a\),
	\[
	\sum_{e\in E(G_a)}x_e
	=
	\sum_{e\in E(G_a)}y_e
	=1.
	\]
	Let \(I_i,O_i\) be the facet sums of these weights.
	Set \(d_a=(I_{i_a^+}-O_{i_a^+})/2\).
	The following conditions are equivalent.
	\begin{enumerate}[label=\textup{(\roman*)},leftmargin=*]
		\item There is a compatible Cartan matrix \(C\) of rank four whose normalized edge weights are \(x_e,y_e\).
		
		\item For each \(a\), there exists \(K_a>0\) with \(K_a+d_ad_{a+1}>0\) such that every edge \(e:i\to j\) of \(G_a\) satisfies
		\[
		x_e y_e=
		\begin{cases}
			p_eK_a
			& \text{if the sign labels of \(i\) and \(j\) agree},\\
			p_e(K_a+d_ad_{a+1})
			& \text{if the sign labels of \(i\) and \(j\) differ}.
		\end{cases}
		\]
	\end{enumerate}
	
	When these conditions hold, the matrix \(C\) in \textup{(i)} is unique up to positive diagonal conjugation.
	The class \([C]\) depends continuously on the weights satisfying \textup{(ii)}.
	Conversely, the normalized edge weights depend continuously on \([C]\).
\end{lemma}

\begin{proof}
	Suppose \textup{(i)} holds, and choose a corresponding matrix \(C\).
	We normalize \(C\) and its left kernel basis so that \(T_a=1\) and \(\ell_{i_a^+}=w_a\) for every \(a\).
	For each \(a\), set \(K_a=m_an_{a+1}\).
	Then
	\[
	K_a>0,
	\qquad
	K_a+d_ad_{a+1}
	=\det(\ell_{i_{a+1}^-},\ell_{i_a^-})>0.
	\]
	The equalities in \textup{(ii)} follow from~\eqref{eq:global-block-products}.
	
	Conversely, assume \textup{(ii)} and set \(H_a=K_a+d_ad_{a+1}\).
	The facet sums satisfy
	\[
	I_{i_a^-}-O_{i_a^-}
	=(1-I_{i_a^+})-(1-O_{i_a^+})
	=-(I_{i_a^+}-O_{i_a^+}).
	\]
	We may assume that \(d_a\ge0\) for every \(a\).
	Indeed, if we interchange the \(+\) and \(-\) labels in one pair \(\mathcal O_b\), then \(d_b\) is replaced by \(-d_b\), while the other \(d_a\) are unchanged.
	The two cases in \textup{(ii)} are exchanged on \(G_{b-1}\) and \(G_b\), because each edge of these graphs has exactly one endpoint in \(\mathcal O_b\).
	We also interchange \(K_a\) and \(H_a\) for \(a=b-1,b\).
	For these two values of \(a\), the identity \(H_a-K_a=d_ad_{a+1}\) remains valid because both sides are multiplied by \(-1\).
	Since \(K_a,H_a\) remain positive, \textup{(ii)} still holds with the new labels and the same weights \(x_e,y_e\).
	
	We seek positive numbers \(m_a,n_a\) such that, for each \(a\),
	\[
	m_a-n_a=d_a,
	\qquad
	m_an_{a+1}=K_a.
	\]
	We define
	\[
	f_a(t)=\frac{K_a}{t+d_a}.
	\]
	Substituting \(m_a=n_a+d_a\), we obtain
	\[
	n_2=f_1(n_1),\quad n_3=f_2(n_2),\quad n_1=f_3(n_3).
	\]
	Since \(K_a>0\) and \(d_a\ge0\), \(F=f_3\circ f_2\circ f_1\) is a continuous strictly decreasing map from \((0,\infty)\) to itself.
	For sufficiently small \(t>0\), \(F(t)\ge F(1)>t\), and for sufficiently large \(t\), \(F(t)\le F(1)<t\).
	Thus \(F\) has a unique positive fixed point \(n_1\).
	We obtain a positive solution by setting \(n_2=f_1(n_1)\), \(n_3=f_2(n_2)\), and \(m_a=n_a+d_a\).
	
	For any fixed choice of sign labels, each \(f_a\) is strictly decreasing wherever its denominator is positive.
	Thus the system has at most one positive solution, even when some \(d_a<0\).
	
	For each \(a\), define
	\[
	\ell_{i_a^+}=w_a,
	\qquad
	\ell_{i_a^-}=m_aw_a+d_aw_{a+1}.
	\]
	Since \(m_a,n_{a+1},H_a>0\), the determinant matrix in~\eqref{eq:global-determinant-matrix} has positive entries.
	For each edge \(e:i\to j\) of \(G_a\), set
	\[
	c_{ij}=-\frac{x_e}{\det(\ell_{\bar j},\ell_i)}<0,
	\qquad
	c_{ji}=-\frac{y_e}{\det(\ell_j,\ell_{\bar i})}<0.
	\]
	By~\eqref{eq:global-determinant-matrix} and \textup{(ii)}, we have
	\[
	c_{ij}c_{ji}
	=\frac{x_e y_e}
	{\det(\ell_{\bar j},\ell_i)\det(\ell_j,\ell_{\bar i})}
	=p_e.
	\]
	If \(i,j\) belong to distinct pairs and \(m_{ij}=2\), set \(c_{ij}=c_{ji}=0\).
	
	We now determine the remaining off-diagonal entries \(c_{\bar j,j}\) for \(j\in\mathcal O_a\).
	For a directed edge \(e\) with endpoints \(i\) and \(j\), we have
	\[
	c_{ij}\det(\ell_{\bar j},\ell_i)
	=\begin{cases}
		-x_e & \text{if }e:i\to j,\\
		y_e & \text{if }e:j\to i.
	\end{cases}
	\]
	From the definitions of \(\ell_{i_a^+},\ell_{i_a^-}\) and \(d_a\), we obtain
	\[
	2\det(\ell_{\bar j},\ell_j)=I_j-O_j
	=\begin{cases}
		2d_a & \text{if }j=i_a^+,\\
		-2d_a & \text{if }j=i_a^-.
	\end{cases}
	\]
	By linearity of the determinant, we have
	\[
	\det\!\left(\ell_{\bar j},\,
	2\ell_j+\sum_{i\in\mathcal O_{a-1}\cup\mathcal O_{a+1}}c_{ij}\ell_i\right)=0.
	\]
	Since \(\ell_{\bar j}\ne0\), there is a unique \(c_{\bar j,j}\in\mathbb R\) such that
	\[
	2\ell_j+c_{\bar j,j}\ell_{\bar j}
	+\sum_{i\in\mathcal O_{a-1}\cup\mathcal O_{a+1}}c_{ij}\ell_i=0.
	\]
	
	We show that \(c_{j,\bar j}\) and \(c_{\bar j,j}\) are negative and have product greater than \(4\).	
	We express each row \(\ell_i\) in the basis \((w_a,w_{a+1})\).
	For each pair \(\mathcal O_b\), the table lists the first coordinates of \(\ell_{i_b^+}\) and \(\ell_{i_b^-}\).
	\[
	\begin{array}{c|cc}
		b   & \ell_{i_b^+} & \ell_{i_b^-}\\ \hline
		a   & 1  & m_a\\
		a+1 & 0  & -d_{a+1}\\
		a-1 & -1 & -n_{a-1}
	\end{array}
	\]
	In the last row, we use \(w_{a-1}=-w_a-w_{a+1}\) and \(d_{a-1}-m_{a-1}=-n_{a-1}\).
	Since \(d_{a+1}\ge0\) and \(n_{a-1}>0\), every row outside \(\mathcal O_a\) has a nonpositive first coordinate.
	For \(j\in\mathcal O_a\) and \(i\notin\mathcal O_a\), we have \(c_{ij}\le0\).
	Hence \(c_{ij}\ell_i\) has a nonnegative first coordinate.
	Comparing first coordinates in the equations for \(j=i_a^+\) and \(j=i_a^-\), we obtain
	\[
	c_{i_a^-,i_a^+}\le-\frac{2}{m_a},
	\qquad
	c_{i_a^+,i_a^-}\le-2m_a.
	\]
	
	We choose an edge \(e:i\to j\) of \(G_{a-1}\).
	Since \(i\in\mathcal O_{a-1}\) and \(c_{ij}<0\), the term \(c_{ij}\ell_i\) has a positive first coordinate.
	Thus at least one of the two inequalities is strict.
	Since \(m_a>0\), we conclude that
	\[
	c_{i_a^-,i_a^+}<0,
	\qquad
	c_{i_a^+,i_a^-}<0,
	\qquad
	c_{i_a^-,i_a^+}c_{i_a^+,i_a^-}>4.
	\]
	
	Set \(c_{jj}=2\) for every \(j\).
	The matrix \(C=(c_{ij})\) is compatible with \(M\).
	Let \(\mathbf L\) be the \(6\times2\) matrix whose \(i\)-th row is \(\ell_i\), for \(i=1,\ldots,6\).
	Since the rows \(w_1\) and \(w_2\) are linearly independent, we have \(\rank\mathbf L=2\).
	By the equations defining \(c_{\bar j,j}\), we have \(C^{\mathsf T}\mathbf L=0\).
	Hence \(\rank C\le4\).
	By Proposition~\ref{prop:cartan-correspondence} and Lemma~\ref{lem:primal-dual}, \(\rank C=4\).
	The columns of \(\mathbf L\) therefore form a basis of \(\ker C^{\mathsf T}\).

	For each edge \(e:i\to j\), we have \(\widehat x_e=x_e\) and \(\widehat y_e=y_e\) by the definitions of \(c_{ij},c_{ji}\).
	Since the \(x_e\) sum to one in each graph, \(T_a=1\) for every \(a\).
	Thus \(C\) has normalized edge weights \(x_e,y_e\), and \textup{(i)} holds.
	
	Suppose \(C\) is any matrix satisfying \textup{(i)}.
	Replacing \(C\) by a suitable positive diagonal conjugate and choosing a basis of its left kernel, we may assume that \(T_a=1\) and \(\ell_{i_a^+}=w_a\) for every \(a\).
	Since every \(G_a\) has at least one edge, condition \textup{(ii)} uniquely determines each \(K_a\) from the weights.
	Moreover, the parameters \(m_a\) and \(n_a\) satisfy \(m_a-n_a=d_a\) and \(m_a n_{a+1}=K_a\).
	Since this system admits a unique positive solution, all rows \(\ell_i\) are uniquely determined by the weights.
	Since \(T_a=1\) for every \(a\), we have \(\widehat x_e=x_e\) and \(\widehat y_e=y_e\).
	For each edge \(e:i\to j\), we recover \(c_{ij}\) and \(c_{ji}\) from the definitions of \(\widehat x_e\) and \(\widehat y_e\).
	The diagonal entries are \(2\), and \(c_{ij}=0\) whenever \(m_{ij}=2\).
	Since \(\ell_{\bar j}\ne0\), the \(j\)-th row of \(C^{\mathsf T}\mathbf L=0\) determines the remaining entry \(c_{\bar j,j}\) uniquely.
	Any two matrices satisfying \textup{(i)} have the same normalized representative.
	Hence they are conjugate by a positive diagonal matrix.
	
	We show that the unique positive solution \((m_a,n_a)_{a=1}^3\) depends continuously on the normalized edge weights satisfying \textup{(ii)}.
	With the facet labels \(i_a^\pm\) fixed, we determine each \(K_a\) from a chosen edge of \(G_a\) using \textup{(ii)}.
	Then each \(d_a\) is linear and each \(K_a\) is polynomial in the weights.
	
	Let \((\widetilde x_e,\widetilde y_e)\) tend to \((x_e,y_e)\) through normalized positive weights satisfying \textup{(ii)}.
	We use tildes to denote the corresponding parameters \(d_a,K_a,m_a,n_a\) and functions \(f_a,F\).
	With \(n_1\) fixed, the three denominators in the composition defining \(\widetilde F(n_1)\) tend to \(m_1,m_2,m_3>0\), respectively.
	In particular, these denominators remain positive for sufficiently close weights.
	Since \(\widetilde K_a\to K_a\) for each \(a\), we have \(\widetilde F(n_1)\to F(n_1)=n_1\).
	At the fixed point \(\widetilde n_1\), the denominators take the values \(\widetilde m_1,\widetilde m_2,\widetilde m_3>0\).
	Since \(\widetilde F\) is strictly decreasing wherever all three denominators are positive, \(\widetilde n_1\) lies between \(n_1\) and \(\widetilde F(n_1)\).
	Hence
	\[
	|\widetilde n_1-n_1|
	\le|\widetilde F(n_1)-n_1|
	\longrightarrow0.
	\]
	Continuity of the remaining parameters then follows from the relations \(n_2=f_1(n_1)\), \(n_3=f_2(n_2)\), and \(m_a=n_a+d_a\).

	Next, we show that the normalized representative \(C\) depends continuously on the weights.
	Since \(\ell_{i_a^+}=w_a\) and \(\ell_{i_a^-}=m_aw_a+d_aw_{a+1}\), every row \(\ell_i\) depends continuously on the weights.
	For each edge \(e:i\to j\), the determinants in the formulas for \(c_{ij}\) and \(c_{ji}\) are positive continuous functions of the weights.
	Hence both entries depend continuously on the weights.
	The diagonal entries are \(2\), and \(c_{ij}=0\) whenever \(m_{ij}=2\).
	For \(j\in\mathcal O_a\), we compare first coordinates in the \(j\)-th row of \(C^{\mathsf T}\mathbf L=0\) with respect to the basis \((w_a,w_{a+1})\).
	In this equation, the coefficient of \(c_{\bar j,j}\) is \(m_a>0\) for \(j=i_a^+\) and \(1\) for \(j=i_a^-\).
	Since the remaining terms are continuous in the weights, so is \(c_{\bar j,j}\).
	Thus \(C\) depends continuously on the weights.
	Since the quotient map \(C\mapsto[C]\) is continuous, the same holds for \([C]\).
	
	Finally, we show that the normalized edge weights \(x_e\) and \(y_e\) depend continuously on \([C]\).
	Let \(C_0\) be a compatible matrix of rank four, and choose an invertible \(4\times4\) submatrix of \(C_0^{\mathsf T}\).
	For every compatible matrix \(C\) of rank four sufficiently close to \(C_0\), the corresponding \(4\times4\) submatrix of \(C^{\mathsf T}\) remains invertible.
	Since \(\rank C=4\), the four selected rows span the row space of \(C^{\mathsf T}\).
	Hence \(C^{\mathsf T}z=0\) is equivalent to the four corresponding equations.
	We set the two free coordinates to \((1,0)\) and \((0,1)\) in turn.
	In each case, we solve for the four selected coordinates.
	The two solutions form a basis of \(\ker C^{\mathsf T}\) and vary continuously with \(C\).
	Let \(\mathbf L\) be the matrix having these two solutions as its columns.
	
	We interchange the columns if necessary so that, for each \(a\), \(\det(\ell_j,\ell_i)>0\) at \(C_0\) whenever \(i\in\mathcal O_a\) and \(j\in\mathcal O_{a+1}\).
	By continuity, these determinants remain positive for \(C\) sufficiently close to \(C_0\).
	
	The unnormalized weights \(\widehat x_e,\widehat y_e\) therefore depend continuously on \(C\).
	Each sum \(T_a\) is positive and depends continuously on \(C\).
	Consequently, for each edge \(e\) of \(G_a\), the normalized weights \(x_e=\widehat x_e/T_{a+1}\) and \(y_e=\widehat y_e/T_a\) are also continuous in \(C\).
	Since they are invariant under positive diagonal conjugation, the induced map \([C]\mapsto(x_e,y_e)_e\) is well-defined and continuous.
\end{proof}

\subsection{Reconstruction from the facet sums}\label{subsec:cube-block-reconstruction}

Lemma~\ref{lem:global-kernel-reconstruction} shows that the normalized edge weights determine the Cartan matrix up to positive diagonal conjugation.
We now determine when prescribed facet sums can be realized by normalized positive edge weights satisfying~\eqref{eq:global-block-products}.
We fix \(a\in\{1,2,3\}\) and first consider \(G_a\).
For \(b\in\{a,a+1\}\), let \(I_k,O_k\) (\(k\in\mathcal O_b\)) be given real numbers.
We assume that these quantities satisfy the following normalization and positivity conditions:

\begin{equation}\label{eq:global-facet-data}
	\begin{gathered}
		I_k,O_k\ge0,\qquad
		\sum_{r\in\mathcal O_b}I_r
		=\sum_{r\in\mathcal O_b}O_r=1,\\[3pt]
		\begin{aligned}
			I_k>0 &\quad\Longleftrightarrow\quad
			\text{an edge of \(G_{b-1}\) ends at \(k\)},\\
			O_k>0 &\quad\Longleftrightarrow\quad
			\text{an edge of \(G_b\) starts at \(k\)}.
		\end{aligned}
	\end{gathered}
\end{equation}

The product relations in~\eqref{eq:global-block-products} depend on both incoming and outgoing sums through \(d_b=(I_{i_b^+}-O_{i_b^+})/2\).
We write \(H_a=K_a+d_ad_{a+1}\), where \(K_a\) is an additional unknown.
We require \(K_a,x_e,y_e\) to satisfy the following conditions:

\begin{equation}\label{eq:global-block-constraints}
	\begin{gathered}
		K_a,H_a>0,\qquad
		x_e,y_e>0\quad(e\in E(G_a)),\\[4pt]
		\sum_{e\text{ starts at }i}y_e=O_i
		\quad(i\in\mathcal O_a),
		\qquad
		\sum_{e\text{ ends at }j}x_e=I_j
		\quad(j\in\mathcal O_{a+1}),\\[4pt]
		x_e y_e=
		\begin{cases}
			p_eK_a
			& \text{if the sign labels of \(i\) and \(j\) agree},\\
			p_eH_a
			& \text{if the sign labels of \(i\) and \(j\) differ}
		\end{cases}
		\quad(e:i\to j\text{ in }G_a).
	\end{gathered}
\end{equation}

The prescribed facet sums need not determine the weights uniquely.
Let \(\mathcal O_a'\subseteq\mathcal O_a\) and \(\mathcal O_{a+1}'\subseteq\mathcal O_{a+1}\) be the sets of vertices that are not isolated in \(G_a\).

\begin{definition}\label{def:global-cycle-parameters}
	Suppose that the underlying undirected graph of \(G_a\) is connected after its isolated vertices are removed.
	Fix a spanning tree \(T\) of this graph.
	Given positive edge weights \(x_e,y_e\) on \(G_a\), choose real numbers \(a_i\) (\(i\in\mathcal O_a'\)) and \(b_j\) (\(j\in\mathcal O_{a+1}'\)) satisfying
	\[
	a_i+b_j=\frac12\log\frac{x_e}{y_e}
	\qquad(e:i\to j\text{ in }T).
	\]
	For each edge \(e:i\to j\) of \(G_a\), set
	\[
	\chi_e=\frac12\log\frac{x_e}{y_e}-a_i-b_j.
	\]
	The values \(\chi_e\) for edges outside \(T\) are called the \emph{cycle parameters} relative to \(T\).
\end{definition}

Because \(T\) is a tree, such \(a_i\) and \(b_j\) exist and are unique up to a shift \(a_i\mapsto a_i+c\) and \(b_j\mapsto b_j-c\) for \(c\in\mathbb R\).
These shifts leave the sums \(a_i+b_j\) unchanged.
Thus each \(\chi_e\) depends only on the weights and \(T\).
Moreover, \(\chi_e=0\) for every edge \(e\) of \(T\).

For \(t\in\mathbb R\), we write \(t_+=\max\{t,0\}\).

\begin{lemma}\label{lem:global-block-reconstruction}
	Assume that \(I_k,O_k\) (\(k\in\mathcal O_a\cup\mathcal O_{a+1}\)) satisfy the conditions in~\eqref{eq:global-facet-data}.
	\begin{enumerate}[label=\textup{(\roman*)},leftmargin=*]
		\item Suppose that the underlying undirected graph of \(G_a\) is connected after its isolated vertices are removed.
		Let \(T\) be a spanning tree of this graph.
		For each edge \(e\) of \(G_a\) outside \(T\), prescribe a value \(\eta_e\in\mathbb R\) for the cycle parameter \(\chi_e\).
		The system~\eqref{eq:global-block-constraints} has a solution \(\bigl(K_a,(x_e,y_e)_{e\in E(G_a)}\bigr)\) with the prescribed cycle parameters if and only if every edge \(e:i\to j\) of \(G_a\) satisfies
		\begin{equation}\label{eq:global-margin-inequality}
			\left(\frac{I_i}{O_i}-1\right)_+
			\left(\frac{O_j}{I_j}-1\right)_+
			<\frac{4}{p_e}.
		\end{equation}
		When these inequalities hold, the solution is unique and depends continuously on the facet sums and the prescribed values \(\eta_e\).
		
		\item Suppose that \(G_a\) consists of two disjoint edges \(i\to j\) and \(\bar i\to\bar j\).
		There exist \(K_a\) and weights \(x_e,y_e\) satisfying~\eqref{eq:global-block-constraints} if and only if
		\begin{equation}\label{eq:global-matching-margins}
			\frac{O_iI_j}{p_{ij}}
			=\frac{O_{\bar i}I_{\bar j}}{p_{\bar i\bar j}}.
		\end{equation}
		Whenever they exist, \(K_a\) and the weights are unique and depend continuously on the facet sums.
	\end{enumerate}
\end{lemma}

\begin{proof}
	Set \(K_0=\max\{0,-d_ad_{a+1}\}\).
	The conditions \(K_a>0\) and \(H_a>0\) are equivalent to \(K_a>K_0\).
	For each edge \(e:i\to j\) of \(G_a\) and \(K\ge K_0\), define
	\[
	k_e(K)=
	\begin{cases}
		p_eK & \text{if the sign labels of \(i\) and \(j\) agree},\\
		p_e(K+d_ad_{a+1}) & \text{otherwise}.
	\end{cases}
	\]
	The product relations in~\eqref{eq:global-block-products} can be written as \(x_e y_e=k_e(K_a)\) for every edge \(e\) of \(G_a\).
	
	We first prove \textup{(i)}.
	We set \(\eta_e=0\) on \(T\).
	For \(K\ge K_0\), we define matrices \(P=P(K)\) and \(Q=Q(K)\), with rows indexed by \(\mathcal O_a'\) and columns indexed by \(\mathcal O_{a+1}'\).
	For each edge \(e:i\to j\) of \(G_a\), we set
	\[
	P_{ij}=\sqrt{k_e(K)}\,e^{\eta_e},
	\qquad
	Q_{ij}=\sqrt{k_e(K)}\,e^{-\eta_e}.
	\]
	All other entries are zero.
	
	For fixed \(K>K_0\), let \(x_e,y_e>0\) satisfy \(x_e y_e=k_e(K)\) and \(\chi_e=\eta_e\) on every edge of \(G_a\).
	By the definition of \(\chi_e\), we have \(\frac12\log(x_e/y_e)=\eta_e+a_i+b_j\).
	Setting \(u_i=e^{a_i}\) and \(v_j=e^{b_j}\), we obtain
	\[
	x_e=P_{ij}u_i v_j,
	\qquad
	y_e=\frac{Q_{ij}}{u_i v_j}
	\qquad(e:i\to j),
	\]
	where \(u=(u_i)_{i\in\mathcal O_a'}\) and \(v=(v_j)_{j\in\mathcal O_{a+1}'}\) are positive column vectors.
	Conversely, for any positive vectors \(u,v\), these formulas give \(x_e y_e=k_e(K)\) and \(\frac12\log(x_e/y_e)=\eta_e+\log u_i+\log v_j\).
	Set \(a_i=\log u_i\) and \(b_j=\log v_j\).
	For each edge \(e:i\to j\) of \(T\), we have \(a_i+b_j=\frac12\log(x_e/y_e)\) since \(\eta_e=0\).
	Hence \(\chi_e=\eta_e\) for every edge \(e\) of \(G_a\).
	
	It remains to impose the facet sum equations on \(u,v\):
	\begin{alignat}{2}
		I_j&=v_j(P^{\mathsf T}u)_j
		&\qquad &(j\in\mathcal O_{a+1}'),\label{eq:global-incoming-equations}\\
		O_i u_i&=\sum_{j\in\mathcal O_{a+1}'}\frac{Q_{ij}}{v_j}
		&\qquad &(i\in\mathcal O_a').\label{eq:global-outgoing-equations}
	\end{alignat}
	Since \(P\) is nonnegative and has no zero columns, \(P^{\mathsf T}u\) is positive for every positive vector \(u\).
	Solving Equation~\eqref{eq:global-incoming-equations} for \(v_j\), we obtain
	\begin{equation}\label{eq:global-v-formula}
		v_j=\frac{I_j}{(P^{\mathsf T}u)_j}>0
		\qquad(j\in\mathcal O_{a+1}').
	\end{equation}
	For \(K\ge K_0\), we define the square matrix \(N(K)\) by
	\begin{equation}\label{eq:global-reconstruction-matrix}
		N_{ii'}(K)=\frac{1}{O_i}
		\sum_{j\in\mathcal O_{a+1}'}\frac{Q_{ij}P_{i'j}}{I_j}
		\qquad(i,i'\in\mathcal O_a').
	\end{equation}
	For each \(i\in\mathcal O_a'\), we substitute~\eqref{eq:global-v-formula} into~\eqref{eq:global-outgoing-equations} and divide both sides by \(O_i>0\).
	The resulting equations can be written as \(N(K)u=u\).
	Thus, for \(K>K_0\), a solution with \(K_a=K\) and \(\chi_e=\eta_e\) exists if and only if there is a positive vector \(u\) satisfying \(N(K)u=u\).
	
	Since the underlying undirected graph on \(\mathcal O_a'\cup\mathcal O_{a+1}'\) is connected and \(|\mathcal O_a'|\le2\), any \(i,i'\in\mathcal O_a'\) have a common neighbor \(j\in\mathcal O_{a+1}'\).
	By~\eqref{eq:global-reconstruction-matrix}, for \(K>K_0\) we have
	\[
	N_{ii'}(K)\ge\frac{Q_{ij}P_{i'j}}{O_iI_j}>0.
	\]
	For a square matrix \(X\), let \(\rho(X)\) denote its spectral radius.
	By Perron~\cite[p.~261]{Perron1907}, the equation \(N(K)u=u\) has a positive solution if and only if \(\rho(N(K))=1\).
	When \(\rho(N(K))=1\), the positive solution \(u\) is unique up to multiplication by a positive scalar.
	
	For fixed facet sums, each \(k_e(K)\) is affine in \(K\) with slope \(p_e>0\).
	Thus every nonzero summand in~\eqref{eq:global-reconstruction-matrix} is strictly increasing in \(K\), and so is every entry of \(N(K)\).
	For \(K_0<K<L\), positive Perron eigenvectors \(z\) of \(N(K)\) and \(w\) of \(N(L)^{\mathsf T}\) satisfy
	\[
	\bigl(\rho(N(L))-\rho(N(K))\bigr)w^{\mathsf T}z
	=w^{\mathsf T}\bigl(N(L)-N(K)\bigr)z>0.
	\]
	Hence \(\rho(N(K))\) is strictly increasing on \((K_0,\infty)\).
	
	Since \(N(K)z=\rho(N(K))z\) and \(z_i>0\), we also have
	\[
	\rho(N(K))\ge N_{ii}(K)
	\qquad(i\in\mathcal O_a').
	\]
	As \(K\to\infty\), each diagonal entry of \(N(K)\) tends to infinity, and hence so does \(\rho(N(K))\).
	The entries of \(N(K)\) are continuous for \(K\ge K_0\), and the spectral radius is continuous in the matrix entries.
	By continuity and strict monotonicity, there is a unique \(K>K_0\) with \(\rho(N(K))=1\) if and only if \(\rho(N(K_0))<1\).
	
	We now express the condition \(\rho(N(K_0))<1\) in terms of the facet sums.
	By the definitions of \(d_a,d_{a+1}\) and the normalization of the facet sums,
	\[
	I_{i_a^\pm}-O_{i_a^\pm}=\pm2d_a,
	\qquad
	O_{i_{a+1}^\pm}-I_{i_{a+1}^\pm}=\mp2d_{a+1}.
	\]
	For an edge \(e:i\to j\), the product \((I_i-O_i)(O_j-I_j)/4\) equals \(-d_ad_{a+1}\) when the sign labels of \(i\) and \(j\) agree and \(d_ad_{a+1}\) when they differ.
	Since \(K_0=(-d_ad_{a+1})_+\), the definition of \(k_e\) gives
	\[
	k_e(K_0)=\frac{p_e}{4}
	\bigl((I_i-O_i)(O_j-I_j)\bigr)_+.
	\]
	
	For each \(b\in\{a,a+1\}\), the two differences \(I_{i_b^\pm}-O_{i_b^\pm}\) have opposite signs unless both are zero.
	Hence every vertex is incident to at most one edge with \(k_e(K_0)>0\).
	At \(K=K_0\), we have \(Q_{ij}P_{i'j}=0\) whenever \(i\ne i'\).
	By~\eqref{eq:global-reconstruction-matrix}, \(N(K_0)\) is diagonal.
	If \(k_e(K_0)>0\), then
	\[
	N_{ii}(K_0)=\frac{k_e(K_0)}{O_iI_j}.
	\]
	If no edge with \(k_e(K_0)>0\) starts at \(i\), then \(N_{ii}(K_0)=0\).
	Consequently, \(\rho(N(K_0))<1\) if and only if
	\begin{equation}\label{eq:global-boundary-margin-inequality}
		p_e\bigl((I_i-O_i)(O_j-I_j)\bigr)_+<4O_iI_j
	\end{equation}
	for every edge \(e:i\to j\) of \(G_a\).
	
	If \(I_i<O_i\) and \(O_j<I_j\), inequality~\eqref{eq:global-boundary-margin-inequality} holds since \(p_e<4\).
	Inequality~\eqref{eq:global-margin-inequality} also holds because its left-hand side is zero.
	In every other case, \(\bigl((I_i-O_i)(O_j-I_j)\bigr)_+=(I_i-O_i)_+(O_j-I_j)_+\).
	Dividing~\eqref{eq:global-boundary-margin-inequality} by \(p_eO_iI_j\), we obtain the equivalent inequality~\eqref{eq:global-margin-inequality}.
	
	It remains to prove uniqueness of the weights and continuous dependence in \textup{(i)}.
	We normalize a positive eigenvector \(u\) of \(N(K_a)\) by \(\sum_{i\in\mathcal O_a'}u_i=1\).
	At \(K=K_a\), Equation~\eqref{eq:global-v-formula} gives \(c^{-1}v\) when \(u\) is replaced by \(cu\).
	Thus the products \(u_i v_j\), and hence the weights \(x_e,y_e\), are unique.
	
	For any \(a_0,b_0\) with \(K_0<a_0<K_a<b_0\), strict monotonicity gives
	\begin{equation}\label{eq:global-root-bracket}
		\rho(N(a_0))<1<\rho(N(b_0)).
	\end{equation}
	The number \(K_0\) depends continuously on the facet sums, and the entries of \(N(K)\) depend continuously on \(K\), the facet sums, and \(\eta_e\).
	Under sufficiently small changes in the facet sums and \(\eta_e\), \(K_0<a_0\) and the inequalities in~\eqref{eq:global-root-bracket} still hold.
	The perturbed equation \(\rho(N(K))=1\) therefore has a unique solution in \((a_0,b_0)\).
	Since \(a_0,b_0\) can be chosen arbitrarily close to \(K_a\), this proves continuous dependence of \(K_a\) on the parameters.
	
	The normalized vector \(u\) is the unique solution of \(N(K_a)u=u\) and \(\sum_{i\in\mathcal O_a'}u_i=1\), because \(1\) is a simple eigenvalue of \(N(K_a)\).
	Since the coefficients of this linear system depend continuously on the parameters, so does \(u\).
	The formulas for \(v_j,x_e,y_e\) then show that the weights depend continuously on the parameters.
	This proves \textup{(i)}.
	
	We next prove \textup{(ii)}.
	Each vertex of \(G_a\) is incident to exactly one edge.
	The facet sum equations therefore reduce to
	\[
	x_e=I_j,\qquad y_e=O_i
	\qquad(e:i\to j).
	\]
	The sign labels agree on \(i\to j\) if and only if they agree on \(\bar i\to\bar j\).
	Hence \(k_e(K)/p_e\) has the same value on both edges for every \(K\ge K_0\).
	Substituting these weights into the product relations in~\eqref{eq:global-block-products}, we obtain~\eqref{eq:global-matching-margins}.
	
	Conversely, assume~\eqref{eq:global-matching-margins}.
	Since \(I_i+I_{\bar i}=O_i+O_{\bar i}=1\), we choose an edge \(e:i\to j\) with \(I_i\le O_i\).
	Using the definitions of \(k_e,K_0\) and the inequality \(p_e<4\), we obtain
	\[
	k_e(K_0)=\frac{p_e}{4}(O_i-I_i)(I_j-O_j)_+
	\le\frac{p_e}{4}O_iI_j<O_iI_j.
	\]
	The equation \(k_e(K_a)=O_iI_j\) therefore has the unique solution
	\begin{equation}\label{eq:global-matching-root}
		K_a=K_0+\frac{O_iI_j-k_e(K_0)}{p_e}>K_0.
	\end{equation}
	Since \(k_e(K_a)/p_e\) has the same value on both edges, condition~\eqref{eq:global-matching-margins} gives \(k_e(K_a)=x_ey_e\) on the other edge as well.
	This proves existence and uniqueness in \textup{(ii)}.
	
	For either edge of \(G_a\), Equation~\eqref{eq:global-matching-root} expresses \(K_a\) as a continuous function of the facet sums.
	The weights \(x_e=I_j\) and \(y_e=O_i\) are also continuous in these sums.
\end{proof}

\subsection{The domain of the parameters}\label{subsec:cube-margin-domain}

\begin{definition}\label{def:global-parameter-domain}
	With spanning trees fixed as in Definition~\ref{def:global-cycle-parameters}, the \emph{parameter domain} \(\mathcal U_{\mathcal G}\) consists of facet sums \(I_i,O_i\) and real cycle parameters \(\chi_e\) satisfying the following conditions:
	\begin{enumerate}[label=\textup{(\roman*)},leftmargin=*]
		\item The facet sums satisfy~\eqref{eq:global-facet-data} for each \(a\in\{1,2,3\}\).
		\item Inequality~\eqref{eq:global-margin-inequality} holds on every edge of each \(G_a\) with at least three edges.
		\item Equation~\eqref{eq:global-matching-margins} holds for each \(G_a\) consisting of two disjoint edges.
	\end{enumerate}
\end{definition}

\begin{proposition}\label{prop:global-parameter-domain}
	Let \(\mathcal G\) be a labeled combinatorial cube.
	Assume that its Coxeter diagram is connected and that \(\mathcal G\) does not satisfy \(\CO\).
	Let \(e_2\) be the number of edges of \(\mathcal G\) labeled by \(2\).
	Then the parameter domain \(\mathcal U_{\mathcal G}\) is homeomorphic to \(\mathbb R^{9-e_2}\).
\end{proposition}

\begin{proof}
Since the conditions on the facet sums do not involve \(\chi_e\), we first consider the allowed facet sums.
In \(G_a\), the two outgoing sums on \(\mathcal O_a\) add to one, as do the two incoming sums on \(\mathcal O_{a+1}\).
If the two sums in a pair are positive, each lies in \((0,1)\) and determines the other.
If only one sum in a pair is positive, it equals one.

If \(G_a\) has one edge or two edges sharing a vertex, then every edge \(i\to j\) satisfies \(O_i=1\) or \(I_j=1\).
Since \(I_i,O_j\le1\), at least one factor on the left-hand side of~\eqref{eq:global-margin-inequality} vanishes.
Hence the inequality holds automatically.

If the underlying undirected graph of \(G_a\) is disconnected after its isolated vertices are removed, then \(G_a\) consists of two disjoint edges.
We write these edges as \(i\to j\) and \(\bar i\to\bar j\).
Since \(O_{\bar i}=1-O_i\) and \(I_{\bar j}=1-I_j\), equation~\eqref{eq:global-matching-margins} is equivalent to
\begin{equation}\label{eq:global-matching-incoming}
	I_j=\frac{p_{ij}(1-O_i)}
	{p_{ij}(1-O_i)+p_{\bar i\bar j}O_i}.
\end{equation}
For \(0<O_i<1\), the right-hand side lies in \((0,1)\) and depends continuously on \(O_i\).

For \(i\in\mathcal O_a\), the outgoing sum \(O_i\) can occur in an equation of the form~\eqref{eq:global-matching-margins} only for \(G_a\), and the incoming sum \(I_i\) only for \(G_{a-1}\).
Thus the equations for distinct graphs involve disjoint sets of facet sums.
For each graph consisting of two disjoint edges, we omit its two incoming sums from the independent coordinates.
For each remaining pair of incoming or outgoing sums, we choose one as a coordinate if both are positive.
Each omitted sum is a uniquely determined continuous function of the chosen coordinates.
The projection onto the chosen coordinates is therefore a homeomorphism from the set of facet sums satisfying conditions \textup{(i)} and \textup{(iii)} of Definition~\ref{def:global-parameter-domain} onto a product of copies of \((0,1)\).

For each pair \(\mathcal O_a\) for which \(G_a\) or \(G_{a-1}\) has at least three edges, we choose one such graph.
We select \(O_{i_a^+}\) if the chosen graph is \(G_a\), and \(I_{i_a^+}\) if it is \(G_{a-1}\).
The selected sum lies in \((0,1)\) because each vertex of \(\mathcal O_a\) is incident to an edge of the chosen graph.
Since the chosen graph has at least three edges, the selected sum does not appear in any equation of the form~\eqref{eq:global-matching-margins}.
We replace a previously chosen coordinate by the other sum in the same pair whenever necessary.
Thus all selected sums are among the independent coordinates.

We project away the selected coordinates one at a time, starting from the domain defined by the inequalities in Definition~\ref{def:global-parameter-domain}\textup{(ii)}.
At the step for \(\mathcal O_a\), let \(t\in(0,1)\) be the selected sum at \(i_a^+\), and let \(z\) denote the other remaining coordinates.
Let \(\mathcal V\) be the set of \((z,t)\) satisfying the inequalities left after the preceding projections.
Since \(G_{a+1}\) has no vertex in \(\mathcal O_a\), its inequalities do not involve \(t\).
Let \(\mathcal W\) be the set of \(z\) satisfying the remaining inequalities on \(G_{a+1}\).
We show that the projection \((z,t)\mapsto z\) maps \(\mathcal V\) onto \(\mathcal W\) and that \(\mathcal V\) is homeomorphic to \(\mathcal W\times(0,1)\).
We construct the homeomorphism by describing each fiber over \(z\in\mathcal W\) as a nonempty open interval with endpoints depending continuously on \(z\).

We fix \(z\in\mathcal W\) and show that the fiber over \(z\) is nonempty.
Let \(c\in[0,1]\) be the entry of \((I_{i_a^+},O_{i_a^+})\) not selected as \(t\).
The value of \(c\) depends only on \(z\).
We set
\[
(t_{i_a^+},c_{i_a^+})=(t,c),
\qquad
(t_{i_a^-},c_{i_a^-})=(1-t,1-c).
\]

For a remaining inequality~\eqref{eq:global-margin-inequality} on an edge \(e:i\to j\) of \(G_a\) or \(G_{a-1}\), let \(k\) be the endpoint of \(e\) in \(\mathcal O_a\).
We write \(L_e\) for the factor at the endpoint outside \(\mathcal O_a\):
\[
L_e=\begin{cases}
	\left(\dfrac{O_j}{I_j}-1\right)_+ & \text{if }i\in\mathcal O_a,\\[4pt]
	\left(\dfrac{I_i}{O_i}-1\right)_+ & \text{if }j\in\mathcal O_a.
\end{cases}
\]
Since \(t\) occurs in no equation of the form~\eqref{eq:global-matching-margins}, the facet sums appearing in \(L_e\) depend only on \(z\).
Thus \(L_e\) and \(c_k\) are nonnegative continuous functions of \(z\), independent of \(t\).

To express the remaining inequalities as affine inequalities in \(t\), we set
\[
\lambda_e=\frac{p_eL_e}{4+p_eL_e}.
\]
Then \(\lambda_e\) is a continuous function of \(z\) with \(0\le\lambda_e<1\).
The factor at \(k\) in~\eqref{eq:global-margin-inequality} is either \((t_k/c_k-1)_+\) or \((c_k/t_k-1)_+\).
Since \(t_k\) is \(t\) or \(1-t\), we have \(t_k>0\).
When the factor is \((t_k/c_k-1)_+\), its denominator \(c_k\) is either \(O_i\) or \(I_j\).
Both are positive by~\eqref{eq:global-facet-data}.
Using the definition of \(\lambda_e\), we obtain the following equivalences:
\[
\begin{aligned}
	L_e(t_k/c_k-1)_+<4/p_e
	&\quad\Longleftrightarrow\quad\lambda_e t_k<c_k,\\
	L_e(c_k/t_k-1)_+<4/p_e
	&\quad\Longleftrightarrow\quad\lambda_e c_k<t_k.
\end{aligned}
\]
For fixed \(z\), the inequalities on the right are affine in \(t\), since \(t_k\) is \(t\) or \(1-t\).

We evaluate the remaining affine inequalities at \(t=c\), where \(t_k=c_k\) for both indices in \(\mathcal O_a\).
If \(c_k>0\), the affine inequality for \(e\) reduces to \(\lambda_e c_k<c_k\), which holds because \(\lambda_e<1\).
Since both sides are continuous in \(t\), the finitely many inequalities with \(c_k>0\) remain strict for \(t\) sufficiently close to \(c\).
If \(c_k=0\), only the inequality \(\lambda_e c_k<t_k\) can occur.
It reduces to \(0<t_k\), which holds for every \(t\in(0,1)\).
We can therefore choose \(t\in(0,1)\) sufficiently close to \(c\) so that all remaining inequalities hold, even when \(c=0\) or \(c=1\).
Thus the fiber over \(z\) is nonempty.

We now express the bounds on \(t_k\) as continuous functions of \(z\).
For an inequality \(\lambda_e t_k<c_k\), we have \(c_k>0\).
Since \(0<t_k<1\), we can rewrite the inequality as
\[
t_k<\frac{c_k}{\max\{c_k,\lambda_e\}}.
\]
For \(0\le\lambda_e\le c_k\), the upper bound equals \(1\).
The inequality \(\lambda_e c_k<t_k\) gives the lower bound \(\lambda_e c_k\).
Both bounds are continuous in \(z\), since \(c_k\) and \(\lambda_e\) are continuous and the denominator in the upper bound is positive.

For \(k=i_a^-\), we substitute \(t_k=1-t\) to obtain bounds on \(t\), interchanging upper and lower bounds.
We include \(0\) among the lower bounds on \(t\) and \(1\) among the upper bounds.
Let \(\alpha(z)\) be the maximum of the lower bounds and \(\beta(z)\) the minimum of the upper bounds.
By construction, the fiber over \(z\) is given by \((\alpha(z),\beta(z))\).
Since the fiber is nonempty, we have \(\alpha(z)<\beta(z)\).
The functions \(\alpha\) and \(\beta\) are continuous because there are only finitely many bounds and each is continuous.

The map
\[
(z,t)\longmapsto
\left(z,\frac{t-\alpha(z)}{\beta(z)-\alpha(z)}\right)
\]
is a homeomorphism from \(\mathcal V\) onto \(\mathcal W\times(0,1)\).
Its inverse is
\[
(z,u)\longmapsto
\bigl(z,(1-u)\alpha(z)+u\beta(z)\bigr).
\]
Both maps are continuous because \(\alpha\) and \(\beta\) are continuous and \(\alpha(z)<\beta(z)\).
The projection introduces no additional inequalities.
We can therefore apply the same construction to the next selected coordinate in \(\mathcal W\).

For each \(G_a\) with at least three edges, we have selected a coordinate for each of \(\mathcal O_a\) and \(\mathcal O_{a+1}\).
Projecting away either selected coordinate removes the remaining inequalities on \(G_a\).
After all selected coordinates have been projected away, no inequality of the form~\eqref{eq:global-margin-inequality} remains.
The coordinates in the final image range independently over \((0,1)\).
At each step, the domain is homeomorphic to the product of the projection image and \((0,1)\).
Thus the set of allowed facet sums is homeomorphic to a product of copies of \((0,1)\).

The cycle parameters \(\chi_e\) range independently over \(\mathbb R\) for every allowed choice of facet sums.
Thus \(\mathcal U_{\mathcal G}\) is homeomorphic to a product of copies of \((0,1)\) and \(\mathbb R\).

Let \(k_a\) be the number of edges of \(G_a\).
If the underlying undirected graph of \(G_a\) is connected after its isolated vertices are removed, let \(v_a\) be the number of nonisolated vertices.
There are \(v_a\) positive sums among the outgoing sums on \(\mathcal O_a\) and the incoming sums on \(\mathcal O_{a+1}\).
Since the sums on each side add to one, there are \(v_a-2\) independent facet sums.
The chosen spanning tree has \(v_a-1\) edges.
There is one cycle parameter for each of the remaining \(k_a-v_a+1\) edges.
The number of parameters for \(G_a\) is therefore
\[
(v_a-2)+(k_a-v_a+1)=k_a-1.
\]

If \(G_a\) consists of two disjoint edges \(i\to j\) and \(\bar i\to\bar j\), equation~\eqref{eq:global-matching-incoming} determines \(I_j\) from \(O_i\).
The facet sums have one free parameter, \(O_i\in(0,1)\), and there are no cycle parameters.
The number of parameters is therefore again \(k_a-1=1\).

No facet sum is counted twice.
The edges of \(G_1,G_2,G_3\) correspond bijectively to the cube edges labeled greater than two.
The total number of parameters is therefore
\[
\sum_{a=1}^3(k_a-1)=(12-e_2)-3=9-e_2.
\]
Since \((0,1)\) is homeomorphic to \(\mathbb R\), the parameter domain \(\mathcal U_{\mathcal G}\) is homeomorphic to \(\mathbb R^{9-e_2}\).
\end{proof}

\begin{proof}[Proof of Theorem~\ref{thm:global-cells}]
	By Proposition~\ref{prop:geometric-cartan-quotient}, we identify \(\Cfour(\mathcal G)\) with the space of positive diagonal conjugacy classes \([C]\) of compatible Cartan matrices of rank four.
	We assign to \([C]\) the facet sums and cycle parameters of its normalized edge weights.
	By Lemma~\ref{lem:global-block-reconstruction}, this defines a map from \(\Cfour(\mathcal G)\) to \(\mathcal U_{\mathcal G}\).
	The map is continuous by Lemma~\ref{lem:global-kernel-reconstruction} and the definitions of the facet sums and cycle parameters.
	
	Lemmas~\ref{lem:global-block-reconstruction} and~\ref{lem:global-kernel-reconstruction} show that each point of \(\mathcal U_{\mathcal G}\) comes from a unique class \([C]\), which depends continuously on the parameters.
	Thus the map is a homeomorphism.
	The conclusion follows from Proposition~\ref{prop:global-parameter-domain}.
\end{proof}

\begin{proof}[Proof of Theorem~\ref{thm:main}]
	Assertion \textup{(i)} follows from Proposition~\ref{prop:empty-criterion}.
	Assertion \textup{(ii)} follows from Theorem~\ref{thm:global-cells}.
\end{proof}

\section{Examples}\label{sec:examples}

\begin{example}\label{ex:right-angled-cube}
	This example shows that the connectedness hypothesis is necessary in Proposition~\ref{prop:strictness} and assertion~\textup{(i)} of Theorem~\ref{thm:main}.
	Let \(\mathcal G\) be a marked cube with opposite facet pairs \(\{\mathcal G_{2k-1},\mathcal G_{2k}\}\) for \(1\le k\le3\).
	We assign order \(2\) to every edge of \(\mathcal G\).
	The connected components of its Coxeter diagram are \(\{1,2\}\), \(\{3,4\}\), and \(\{5,6\}\).
	Each component consists of two nodes joined by an edge labeled by \(\infty\).
	The labeled cube \(\mathcal G\) satisfies \(\CO\).
	
	We use the standard coordinates \((x_1,x_2,x_3,x_4)\) on \(V\).
	Let \(\mathbf e_1,\mathbf e_2,\mathbf e_3\) be the first three standard basis vectors of \(V\).
	For \(1\le k\le3\), we set
	\[
	\begin{aligned}
		\alpha_{2k-1}(x_1,x_2,x_3,x_4)&=x_k-x_4,
		& v_{2k-1}&=2\mathbf e_k,\\
		\alpha_{2k}(x_1,x_2,x_3,x_4)&=-x_k-x_4,
		& v_{2k}&=-2\mathbf e_k.
	\end{aligned}
	\]
	Since \(\alpha_i(v_i)=2\) for \(1\le i\le6\), the family \(\mathbf a=(\alpha_i,v_i)_{i=1}^6\) is a reflection pair.
	For adjacent facets \(\mathcal G_i,\mathcal G_j\), we have \(\alpha_i(v_j)=0\).
	For opposite facets, we have
	\[
	\alpha_{2k-1}(v_{2k})
	=\alpha_{2k}(v_{2k-1})
	=-2
	\qquad(1\le k\le3).
	\]
	Thus \(\mathbf a\) satisfies the Vinberg conditions \textup{(V1)}--\textup{(V4)} for \(\mathcal G\).
	
	Its fundamental cone is
	\[
	\widetilde\Delta_{\mathbf a}
	=\{(x_1,x_2,x_3,x_4)\in V\mid |x_i|\le x_4\text{ for }1\le i\le3\}.
	\]
	Since all three inequalities are strict at \((0,0,0,1)\), condition \textup{(V5)} holds.
	Every nonzero point of this cone has \(x_4>0\).
	In the affine chart \(x_4=1\), its projectivization is the standard cube \([-1,1]^3\).
	Hence \(\mathbf a\in\CtildeFour(\mathcal G)\).
	
	With respect to the facet order \(\mathcal G_1,\ldots,\mathcal G_6\), the Cartan matrix is
	\[
	C
	=\diag(C_{\mathrm{opp}},C_{\mathrm{opp}},C_{\mathrm{opp}}),
	\qquad
	C_{\mathrm{opp}}=
	\begin{pmatrix}
		2&-2\\
		-2&2
	\end{pmatrix}.
	\]
	Consequently,
	\[
	\rank C=3,
	\qquad
	\mu_{12}=\mu_{34}=\mu_{56}=4.
	\]
	
	The \(\mathcal H\)-orbit of \(\mathbf a\) defines a point of \(\Cfour(\mathcal G)\).
	The representation \(\rho_{\mathbf a}\) is not strict, since \(\mu_{12}=4\).
	Thus the connectedness hypothesis in Proposition~\ref{prop:strictness} is necessary.
	The cube \(\mathcal G\) satisfies \(\CO\), and \(\Cfour(\mathcal G)\ne\varnothing\).
	The connectedness hypothesis in assertion~\textup{(i)} of Theorem~\ref{thm:main} is therefore also necessary.
\end{example}

\begin{example}\label{ex:e2-seven-global-coordinates}
	This example makes the global coordinates constructed in Section~\ref{sec:global-cells} explicit for a cube with \(e_2=7\).
	Let \(\mathcal G\) be a labeled combinatorial cube.
	We set
	\[
	m_{13}=m_{14}=6,
	\qquad
	m_{35}=m_{46}=m_{16}=4.
	\]
	We label all remaining edges by \(2\).
	Then \(e_2=7\), and the directed graphs \(G_1,G_2,G_3\) have edge sets
	\[
	E(G_1)=\{1\to3,1\to4\},
	\qquad
	E(G_2)=\{3\to5,4\to6\},
	\qquad
	E(G_3)=\{6\to1\}.
	\]
	The Coxeter diagram is connected, and \(\mathcal G\) does not satisfy \(\CO\).
	Since none of the graphs \(G_1,G_2,G_3\) contains an undirected cycle, there are no cycle parameters.
	
	For a point of \(\Cfour(\mathcal G)\), we write \(I_i,O_i\) for the facet sums of its normalized edge weights.
	We set \(s=O_3\) and \(t=I_3\), so that \(s,t\in(0,1)\).
	Using the normalization equations and~\eqref{eq:global-matching-margins}, we obtain
	\[
	\begin{aligned}
		(I_1,\ldots,I_6)&=(1,0,t,1-t,1-s,s),\\
		(O_1,\ldots,O_6)&=(1,0,s,1-s,0,1).
	\end{aligned}
	\]
	We choose \(i_1^+=1\), \(i_2^+=3\), and \(i_3^+=5\).
	Equation~\eqref{eq:global-block-products} gives the following normalized edge weights:
	\[
	\begin{array}{c|ccccc}
		e&1\to3&1\to4&3\to5&4\to6&6\to1\\ \hline
		p_e&3&3&2&2&2\\
		x_e&t&1-t&1-s&s&1\\
		y_e&1-t&t&s&1-s&1
	\end{array}.
	\]
	
	Conversely, every \((s,t)\in(0,1)^2\) gives facet sums satisfying~\eqref{eq:global-facet-data}.
	Equation~\eqref{eq:global-matching-margins} holds on \(G_2\), while~\eqref{eq:global-margin-inequality} holds automatically on \(G_1\) and \(G_3\).
	By Lemma~\ref{lem:global-block-reconstruction}, the corresponding weights are uniquely determined and are given by the table.
	Lemma~\ref{lem:global-kernel-reconstruction} then gives a unique positive diagonal conjugacy class of compatible Cartan matrices of rank four.
	
	We choose the representative satisfying \(c_{12}=c_{13}=c_{14}=c_{35}=c_{46}=-1\).
	This representative is unique because the five corresponding edges form a spanning tree of the Coxeter diagram.
	We set
	\[
	\begin{aligned}
		b&=3(t-s)+2t(1-s)(1-t),\\
		r&=\frac{b+\sqrt{b^2+48st(1-s)(1-t)}}{12s(1-t)}>0.
	\end{aligned}
	\]
	Using~\eqref{eq:global-determinant-matrix} and the reconstruction formulas in the proof of Lemma~\ref{lem:global-kernel-reconstruction}, we obtain the following matrix in the facet order \(\mathcal G_1,\ldots,\mathcal G_6\):
	\[
	C(s,t)=
	\begin{pmatrix}
		2&-1&-1&-1&0&-r\\[5pt]
		-\frac{(4-t-3s)r+2(1-s)}{(1-t)r}&2&0&0&0&0\\[5pt]
		-3&0&2&-\frac{2t+3r}{1-t}&-1&0\\[5pt]
		-3&0&-\frac{2(1-t)+1/r}{t}&2&0&-1\\[5pt]
		0&0&-2&0&2&-2r(t+3r)\\[5pt]
		-\frac{2}{r}&0&0&-2&-\frac{2(1+(1-t)r)}{3r^2}&2
	\end{pmatrix}.
	\]
	
	By Proposition~\ref{prop:geometric-cartan-quotient}, we regard \([C(s,t)]\) as a point of \(\Cfour(\mathcal G)\).
	The map
	\[
	(0,1)^2\longrightarrow\Cfour(\mathcal G),
	\qquad
	(s,t)\longmapsto[C(s,t)]
	\]
	is bijective, with inverse \([C]\mapsto(O_3,I_3)\).
	The matrix \(C(s,t)\) depends continuously on \((s,t)\), and the inverse is continuous by Lemma~\ref{lem:global-kernel-reconstruction}.
	Thus \(\Cfour(\mathcal G)\) is homeomorphic to \((0,1)^2\).
\end{example}

\end{document}